\documentclass[12pt, a4paper]{amsart}

\usepackage[hmargin=30mm, vmargin=25mm, includefoot, twoside]{geometry}
\usepackage[bookmarksopen=true]{hyperref}

\usepackage{amsfonts,amssymb,verbatim}
\usepackage{latexsym}
\usepackage{mathrsfs}
\usepackage{stmaryrd}
\usepackage{xspace}
\usepackage{enumerate, paralist}
\usepackage{graphicx}
\usepackage[all]{xy}
\usepackage{extarrows}

\usepackage[usenames,dvipsnames]{color}

\usepackage{txfonts, pxfonts}

\usepackage{amsthm}
\usepackage{amsmath}
\usepackage{tikz}

\usepackage[tbtags]{mathtools}

\newtheorem{thm}{Theorem}[section]
 \newtheorem{cor}[thm]{Corollary}
 \newtheorem{lem}[thm]{Lemma}
 \newtheorem{prop}[thm]{Proposition}

\newtheorem{introthm}{Theorem}

\numberwithin{equation}{section}

 \theoremstyle{definition}
  \newtheorem{defn}[thm]{Definition}

 \theoremstyle{remark}
 \newtheorem{rem}[thm]{Remark}

\newtheorem*{claim*}{Claim}

\def\G{\mathcal G}
\def\s{\mathrm{s}}
\def\r{\mathrm{r}}

\def\supp{\mathrm{supp}}

\def\N{\mathbb N}

\begin{document}

\title{Tracial $\mathcal{Z}$-stability and almost elementariness of groupoids}
\author{Xulong Lu}

\address[Xulong Lu]{Research Center for Operator Algebras, School of Mathematical Sciences, East China Normal University, 500 Dongchuan Road, Shanghai, 200241, China.}
\email{52290155009@stu.ecnu.edu.cn}

\thanks{This work is partially supported by the National Natural Science Foundation of China (NSFC), Grant No. 12571135.}

\begin{abstract}
Let $\G$ be a second countable, Hausdorff \'{e}tale groupoid with compact infinite unit space. We prove that if $\G$ is also minimal, principal and topologically amenable, and $\G^{(0)}$ admits a $\G$-invariant Borel probability measure, then $\G$ has the groupoid small boundary property if and only if the inclusion $C(\G^{(0)})\subseteq C_r^*(\G)$ has uniform property $\Gamma$. Under the same hypotheses, we moreover show that $\G$ is almost elementary if and only if the inclusion $C(\G^{(0)})\subseteq C_r^*(\G)$ is tracially $\mathcal{Z}$-stable. These results recover the corresponding results in the group case by transformation groupoids, and provide new applications for orbit-breaking groupoids.
\end{abstract}

\date{\today}

\maketitle


\parskip 4pt

\section{Introduction}

The dynamics of a minimal homeomorphism can impose strong restrictions on its crossed product, even when the underlying space is infinite-dimensional. Let $T$ be a minimal homeomorphism of an infinite
compact metrizable space $X$. Elliott and Niu showed that if $(X,T)$ has mean dimension zero, then $C(X)\rtimes_T\mathbb Z$ absorbs the Jiang--Su algebra which arose in connection to the Elliott classification program (see \cite{elliott2017minimal} for more details). It follows that this crossed product has nuclear dimension at most one (\cite{castillejos2021nuclear,winter2010nuclear}). In this context, one way to investigate when mean dimension vanishes is through the small boundary property.

The small boundary property requires that every point have arbitrarily small open neighbourhoods whose boundaries have measure zero for every invariant probability measure (see \cite{lindenstrauss2000mean} for more details). Lindenstrauss and Weiss showed that a basis of open sets whose boundaries are null for every invariant probability measure forces mean dimension zero (\cite{lindenstrauss2000mean}). On the other hand, for a $\mathbb Z$-system admitting an infinite minimal system as a factor, Lindenstrauss also established the converse (\cite{lindenstrauss1999mean}). For these systems, the small boundary property characterizes vanishing mean dimension (see, e.g., \cite{gromov1999topological,lindenstrauss2000mean}) in terms of arbitrarily small neighbourhoods in the original space.

There is another reason to study cuts of the phase space. In a groupoid with totally disconnected unit space one can ask when a clopen set can be moved onto another by arrows. For minimal almost finite groupoids on the Cantor set, Matui showed that equality of the classes of two clopen sets in zeroth groupoid homology detects exactly when an element of the topological full group carries one onto the other (\cite{matui2012homology}). Then Kerr generalised Matui's notion of almost finiteness to free actions on compact spaces using towers with open levels, and proved that it yields $\mathcal Z$-stability of the crossed product (\cite{kerr2020dimension}). Beyond the zero-dimensional case, the boundaries of the tower levels are generally nonempty. An open castle may leave a nonempty remainder even when its measure is uniformly small over all invariant probability measures. Under minimality, strict comparison allows such a sufficiently small remainder to be moved into any prescribed nonempty open set (see \cite{kerr2020almost} for more details).

Passing from an action to its crossed product leaves a distinguished commutative subalgebra, i.e., the continuous functions on the phase space vanishing at infinity (\cite{sims2017hausdorff}). Furthermore, Renault's reconstruction theorem (see \cite[Theorem~5.9]{renault2008cartan}) identifies what the choice of a Cartan subalgebra retains: the pair determines the associated groupoid and its twist up to isomorphism. This perspective highlights the significance of studying properties of Cartan pairs. Li proved that every classifiable simple $C^*$-algebra admits a Cartan subalgebra (\cite{li2020cartan}), and it is shown in \cite{barlak2017cartan} that the existence of such a subalgebra in a separable nuclear $C^*$-algebra implies the universal coefficient theorem. These results suggest asking which regularity properties of groupoids can be observed by tracial properties of the inclusion $C(\G^{(0)})\subseteq C_r^* (\G)$. For the ambient algebra, the connection is already precise. In the simple, separable, unital, nuclear, infinite-dimensional setting with traces, uniform property $\Gamma$ together with strict comparison characterizes $\mathcal Z$-stability (see \cite{castillejos2022uniform} for more details). Moreover, requiring the trace-dividing elements to come from the diagonal gives this question a dynamical meaning (\cite{kerr2020almost,kopsacheilis2026uniform}).

Now let $\G$ be an \'etale groupoid with compact unit space, and let $M(\G)$ denote its invariant Borel probability measures. If the boundary of an open set $U\subseteq \G^{(0)}$ is null for every measure in $M(\G)$, then the boundary can be removed without losing any measure-theoretic information. The groupoid small boundary property requires that such sets form a basis (see \cite{ma2026elementaryetalegroupoids} for more details). In the case of group action $\Gamma\curvearrowright X$, it was shown in \cite{kopsacheilis2026uniform} that the small boundary property of the action can be detected through the tracial regularity properties of the corresponding C*-algebra inclusions $C(X) \subseteq C(X)\rtimes_r \Gamma$. Recall that the restriction of a trace on $C_r^*(\G)$ to $C(\G^{(0)})$ is a $\G$-invariant probability measure, and every invariant probability measure $\mu$ extends to the trace $\mu\circ E$, where $E$ is the canonical conditional expectation (\cite{li2024tracial}). Moreover, commutation
with functions supported on open bisections imposes a compatibility condition on diagonal elements.

For actions of countable amenable groups, connections among these regularity properties already appear in the work of Kerr and Szab\'o. For free actions on compact metrizable spaces they characterized the small boundary property by almost finiteness in measure (see \cite[Theorem~5.6]{kerr2020almost}). Their construction also gives diagonal central sequences that divide traces into equal parts (see \cite[Theorem~9.4, Remark~9.6]{kerr2020almost}). Furthermore, Kopsacheilis, Liao, Tikuisis and Vaccaro proved the converse for free actions of countably infinite discrete amenable groups. In their formulation, the small boundary property, uniform property $\Gamma$ of the crossed product inclusion, and complemented partitions of unity for that inclusion are
equivalent (see \cite{kopsacheilis2026uniform} for more details). The distinction between the two operator-algebraic conditions is useful
here. Uniform property $\Gamma$ divides each trace equally on every diagonal test function. Complemented partitions of unity (CPoU) allow the choice of piece to depend on which of several positive diagonal elements has small trace (see \cite{kopsacheilis2026uniform} for more details).

For a general \'etale groupoid, the partial homeomorphisms implementing the dynamics have different domains. Ma and Wu's theory of almost elementary groupoids supplies open castles for this purpose even when the unit space has no clopen basis (\cite{ma2026elementaryetalegroupoids}). We first isolate a part of the argument that works before any castle approximation is available. This result recovers \cite[Theorem~5.1]{kopsacheilis2026uniform} by transformation groupoids, and removes the amenability assumption therein.

\begin{introthm}[Theorem~\ref{thm: weak CPOU of groupoid C*-algebra}]\label{introthm:Weak CPOU of groupoid}
Let $\G$ be a second countable Hausdorff \'etale groupoid with compact unit space. If $M(\G)\ne\varnothing$, then $C(\G^{(0)})\subseteq C_r^*(\G)$ has weak complemented partitions of unity.
\end{introthm}

In weak CPoU the pieces are positive contractions and need not be pairwise orthogonal (see \cite[Definition~4.2]{kopsacheilis2026uniform}). The proof uses the canonical conditional expectation $E:C_r^*(\G)\to C(\G^{(0)})$ to move positive contractions onto the diagonal. For functions $n\in C_c(\G)$ supported on open bisections, the identity $E(nan^*)=nE(a)n^*$ controls the commutators after applying $E$. This accounts for the generality of Theorem~\ref{introthm:Weak CPOU of groupoid}, which requires neither amenability nor principality.
Then by \cite[Proposition~4.4]{kopsacheilis2026uniform}, uniform property $\Gamma$ provides the additional divisibility needed to obtain partitions by orthogonal projections.

\begin{introthm}[Theorem~\ref{thm:our main result for equivalence of GSBP}]\label{introthm:equivalence of GSBP,WPOU,property gamma}
Let $\G$ be a second countable, Hausdorff, minimal, principal, topologically amenable \'etale groupoid with compact infinite unit space and $M(\G)\ne\varnothing$. The following conditions are equivalent.
\begin{enumerate}
\item $\G$ has the groupoid small boundary property.
\item $C(\G^{(0)})\subseteq C_r^*(\G)$ has uniform property $\Gamma$.
\item $C(\G^{(0)})\subseteq C_r^*(\G)$ has complemented partitions of unity.
\end{enumerate}
\end{introthm}

For the implication from small boundaries to uniform property $\Gamma$, we construct a compact zero-dimensional $\G$-space $Y$ over $\G^{(0)}$ (see Proposition~\ref{prop:construction of compact metrizable zero-dimensional G-space}). The model for this construction in the group-action setting is the extension with singleton fibres of full measure (see \cite[Theorem~5.5]{kerr2020almost}). The construction starts with a countable family of sets with null boundary and closes it under the partial homeomorphisms of a basis of bisections. The anchor map $\pi\colon Y\to \G^{(0)}$ is one-to-one over a dense invariant Borel set of full measure for every $\mu\in M(\G)$. Moreover, the semidirect product $\G\ltimes Y$ is ample, so under the hypotheses of Theorem~\ref{introthm:equivalence of GSBP,WPOU,property gamma}, the dichotomy of Elek and Tim\'ar gives almost finiteness of $\G\ltimes Y$ (see \cite[Theorem~1]{elek2026almost}). In Proposition~\ref{prop:with G minimal, Y have relative uniform property gamma} we use the diagonal elements in Ma's proof of uniform property $\Gamma$ for ample groupoids (see \cite{ma2021fiberwise}). The point of the singleton fibres is that the images of distinct members of a clopen partition of $Y$ can overlap only on a set null for every invariant measure. This allows us to approximate their characteristic functions by pullbacks from $C(\G^{(0)})$ in uniform tracial $2$-norm and hence to descend the diagonal witnesses for uniform property $\Gamma$ (Theorem~3.10).

The same extension $\pi:Y\to \G^{(0)}$ also produces open castles in $\G$ whose levels leave a remainder of arbitrarily small measure, uniformly over $M(\G)$ (see Theorem~\ref{thm:GSBP implies almost elementary in measure}). Furthermore, almost elementariness of groupoids requires that the remainder be movable into a prescribed nonempty open set (\cite[Theorem~8.13]{ma2026elementaryetalegroupoids}). In this context, groupoid strict comparison supplies precisely this step, which converts strict inequalities $\mu(U)<\mu(V)$ for all invariant measures into comparison of the open sets $U$ and $V$ by an open s-section (see, e.g., \cite{ma2022purely,ma2026elementaryetalegroupoids}).
On the algebraic side the corresponding control is expressed by tracial $\mathcal Z$-stability of the inclusion $C(\G^{(0)})\subseteq C_r^*(\G)$, in the sense of Liao and Tikuisis (\cite{liao2022almost}). Then we obtain the following theorem, which is our main result, and recovers \cite[Corollary~5.6]{kopsacheilis2026uniform} by transformation groupoids.

\begin{introthm}[Theorem~\ref{thm:equivalence between regularity properties}]\label{introthm:equivalence between regularity properties}
Let $\G$ satisfy the hypotheses of Theorem~B, and set $D=C(\G^{(0)})$ and $A=C_r^*(\G)$. The following conditions are equivalent.
\begin{enumerate}
\item $\G$ is almost elementary.
\item The inclusion $D\subseteq A$ is tracially $\mathcal Z$-stable.
\item The inclusion $D\subseteq A$ has uniform property $\Gamma$ and $\G$
has groupoid strict comparison.
\item $\G$ has the groupoid small boundary property and groupoid strict
comparison.
\end{enumerate}
\end{introthm}
Finally, we apply our results to several examples, including transformation groupoids and orbit-breaking groupoids, and establish corresponding results.

\noindent\textbf{Organization}. Section~2 recalls background on \'etale groupoids, their actions and reduced $C^*$-algebras, together with tracial ultrapowers. In Section~3, we construct a zero-dimensional $\G$-space and use it to show that the groupoid small boundary property implies uniform property $\Gamma$ of the canonical inclusion $C(\G^{(0)})\subseteq C_r^*(\G)$. Section~4 establishes weak complemented partitions of unity for this inclusion, proving Theorem~\ref{introthm:Weak CPOU of groupoid}. In Section~5, we combine these results to prove Theorem~\ref{introthm:equivalence of GSBP,WPOU,property gamma}, relate the small boundary property and comparison to almost elementariness, and establish the equivalences in Theorem~\ref{introthm:equivalence between regularity properties}. We conclude with applications to transformation groupoids and orbit-breaking groupoids.

\noindent\textbf{AI use statement.}
The problems studied in this paper originate from the author's long-standing research on groupoid C*-algebras. Inspired by the corresponding works in the group setting (see \cite{kopsacheilis2026uniform,liao2022almost}), and related notions and proof techniques developed in the groupoid setting (see \cite{ma2022purely,ma2026elementaryetalegroupoids}), the author independently developed the proofs of the new results presented in this paper without the assistance of AI (with the following exceptions: during a review of the proofs using ChatGPT-6 Astra, it was discovered that the principality assumption in Theorem~\ref{thm: weak CPOU of groupoid C*-algebra} could be removed by adapting the proof of \cite[Theorem~5.2]{kopsacheilis2026uniform} rather than just applying \cite[Theorem~5.2]{kopsacheilis2026uniform}. In addition, ChatGPT assisted with proving Lemma~\ref{lem:groupoid-comparison-implies-relative-comparison} and providing the example of orbit-breaking groupoids). All mathematical arguments were carefully examined, corrected and refined by the author, who takes full responsibility for the results and final manuscript. ChatGPT-6 was also used for proofreading and grammatical corrections.

\section{Preliminaries}\label{sec:preliminaries}
We recall some basic background on \'{e}tale groupoids and C*-algebras. For details we refer the reader to \cite{anantharaman2000amenable,kopsacheilis2026uniform,renault1980groupoid}. We first record several fundamental definitions and results for locally compact Hausdorff \'{e}tale groupoids.

\subsection{Groupoids and their actions}
\label{subsec:groupoid-basics}

Recall that a \emph{groupoid} $\mathcal{G}$ is a small category consisting of a set $\mathcal{G}$, a subset $\mathcal{G}^{(0)}$ called the \emph{unit space}, two maps $\s,\r:\mathcal{G}\rightarrow \mathcal{G}^{(0)}$ called the \emph{source} and the \emph{range} maps, respectively, a composition law $(\gamma_1,\gamma_2) \mapsto \gamma_1\gamma_2$ for $(\gamma_1,\gamma_2)\in \mathcal{G}^{(2)}\coloneqq \{(\gamma_1,\gamma_2)\in \mathcal{G}\times \mathcal{G} ~|~\s(\gamma_1)=\r(\gamma_2)\}$ and an inverse map $\gamma \mapsto \gamma^{-1}$. These operations satisfy a couple of axioms, including the associativity law and the fact that the elements of $\mathcal{G}^{(0)}$ act as units.  For $A,B\subseteq \mathcal{G}$, we denote $A^{-1}\coloneqq\{\gamma^{-1} ~|~ \gamma\in A\}$ and
\[
A \cdot B\coloneqq\{\gamma\in \mathcal{G} ~|~ \gamma=\gamma_1\gamma_2~\text{where}~\gamma_1\in A,\gamma_2 \in B\text{ with }\s(\gamma_1)=\r(\gamma_2)\}.
\]
 A subset $U\subseteq \mathcal{G}$ is called a \emph{bisection} if the restrictions of $\s,\r$ to $U$ are injective and recall that we have the induced bijection $\theta_U\coloneqq\r|_U \circ (\s|_U)^{-1}: \s(U)\rightarrow \r(U)$.

 \begin{defn}\label{etale topological groupoid}
A locally compact Hausdorff groupoid is a groupoid endowed with a locally compact Hausdorff topology for which multiplication and inversion are continuous, where $\G^{(2)}$ carries the subspace topology inherited from $\G\times \G$. 
 \end{defn}
A locally compact Hausdorff groupoid $\G$ is \emph{\'{e}tale} if $r:\G\to \G^{(0)}$ is a local homeomorphism. Equivalently, its source map is a local homeomorphism. In this case, $r,s$ are open and continuous, and $\theta_U:\s(U)\rightarrow \r(U)$ is a homeomorphism for any open bisection $U\subseteq \G$. Moreover, it is easy to check that a locally compact Hausdorff \'{e}tale groupoid has a basis of open bisections; under second countability, such a basis can be chosen countable. We say a locally compact Hausdorff \'{e}tale groupoid $\G$ is \emph{ample} if it has a basis of compact open bisections. Throughout this paper, we shall limit ourselves to the locally compact Hausdorff \'{e}tale case.

For any $x\in \G^{(0)}$, denote by
\[
    \G_x=s^{-1}(x),\quad
    \G^x=r^{-1}(x),\quad\text{and}\quad
    \G_x^x=\G_x\cap \G^x.
\]
These are the source fibre, range fibre and isotropy group at $x$, respectively. We also denote by
\[
    \operatorname{Iso}(\G)
    =
    \{\gamma\in \G:s(\gamma)=r(\gamma)\}
    =
    \bigcup_{x\in \G^{(0)}}\G_x^x.
\]
the isotropy of the groupoid $\G$. We say a groupoid $\G$ is \emph{principal} if
$\operatorname{Iso}(\G)=\G^{(0)}$, and it is \emph{topologically principal} if the subset $\{x\in \G^{(0)}:\G_x^x=\{x\}\}$ is dense in $\G^{(0)}$.

A subset $Z\subseteq \G^{(0)}$ is called \emph{$\G$-invariant} if $r(s^{-1}(Z))=Z$, and we say a groupoid $\G$ is \emph{minimal} if every orbit $\G\cdot x$ is dense in $\G^{(0)}$. Equivalently, $\G$ is minimal if its unit space has no nonempty proper closed $\G$-invariant subset.

\begin{defn}\label{defn:continuous left-G space}
Let $\G$ be a locally compact Hausdorff groupoid. A \emph{continuous left $\G$-space} consists of a topological space $Y$, a continuous anchor map $\pi:Y\to \G^{(0)}$, and a continuous map
\[
    \G\,{}_s\!*\!_\pi Y\longrightarrow Y,
    \qquad
    (\gamma,y)\longmapsto\gamma\cdot y,
\]
where $\G\,{}_s\!*\!_\pi Y=\{(\gamma,y)\in \G\times Y:s(\gamma)=\pi(y)\}$, such that
\[
    \pi(\gamma\cdot y)=r(\gamma),\qquad
    \pi(y)\cdot y=y, \quad \text{and}\quad (\gamma_2 \gamma_1)\cdot y
    =
    \gamma_2\cdot(\gamma_1\cdot y)
\]
whenever the expressions are defined.
\end{defn}

Given a left $\G$-space $(Y,\pi)$, the associated \emph{semi-direct product groupoid} $\G\ltimes Y$ is defined (as a set) to be $\G\,{}_s\!*\!_\pi Y$, with 
\[
\begin{aligned}
    s(\gamma,y)&=y,\\
    r(\gamma,y)&=\gamma\cdot y,\\
    (\gamma,\eta\cdot y)(\eta,y)&=(\gamma\eta,y),\\
    (\gamma,y)^{-1}
    &=(\gamma^{-1},\gamma\cdot y).
\end{aligned}
\]
Clearly $(\pi(y),y)\mapsto y$ is a homeomorphism from the unit space of $\G\ltimes Y$ onto $Y$. 
\begin{prop}\label{prop:principal etale property inherited from groupoid to G-space}
Let $\G$ be a locally compact Hausdorff \'{e}tale groupoid and $Y$ be a continuous left $\G$-space, then the associated \emph{semi-direct product groupoid} $\G\ltimes Y$ satisfies the following:
\begin{enumerate}
    \item If $Y$ is locally compact Hausdorff, then $\G\ltimes Y$ is locally compact Hausdorff \'{e}tale;
    \item If $\G$ is principal, then $\G\ltimes Y$ is principal.
\end{enumerate}
\end{prop}

\subsection{Topological amenability}
\label{subsec:topological-amenability}

Recall that a \emph{continuous system of probability measures} for $\G$ is a system
$\{m^x~|~x\in \G^{(0)}\}$ of Radon probability measures $m^x$ on $\G$ with the support of $m^x$ contained in $\G^x$ such that
\[
    x\longmapsto\int_{\G}f(\eta)\,dm^x(\eta)
\]
is continuous for every $f\in C_c(\G)$.

For $\gamma\in \G$, left multiplication gives a bijection
\[
    L_\gamma:\G^{s(\gamma)}\longrightarrow \G^{r(\gamma)},
    \qquad
    L_\gamma(\eta)=\gamma\eta.
\]

\begin{defn}
We say a locally compact Hausdorff \'{e}tale groupoid $\G$ is \emph{topologically amenable} if there exists a net $m_i=(m_i^x)_{x\in \G^{(0)}}$ of continuous systems of probability measures such that,
for every compact subset $K\subseteq \G$,
\[
    \sup_{\gamma\in K}
    \left\|
        (L_\gamma)_*m_i^{s(\gamma)}
        -
        m_i^{r(\gamma)}
    \right\|_1
    \longrightarrow0,
\]
 where $L_\gamma:\G^{s(\gamma)}\longrightarrow \G^{r(\gamma)}$ denotes the left multiplication, and $\|\cdot\|_1$ denotes the total variation norm.
\end{defn}

Since the fibres are discrete, the norm in this definition can be written as
\[
    \sum_{\eta\in \G^{r(\gamma)}}
    \left|
        m_i^{s(\gamma)}(\{\gamma^{-1}\eta\})
        -
        m_i^{r(\gamma)}(\{\eta\})
    \right|.
\]
We refer to \cite{anantharaman2000amenable} for more details on amenability and record the following.

\begin{prop}{\cite[Corollary~2.2.10]{anantharaman2000amenable}}\label{prop:amenability inherited from groupoid to G space}
Let $\G$ be a locally compact Hausdorff topologically amenable \'{e}tale groupoid and $Y$ be a locally compact Hausdorff continuous left $\G$-space. Then the associated semi-direct product groupoid $\G\ltimes Y$ is topologically amenable.
\end{prop}

\subsection{Reduced groupoid \texorpdfstring{$C^*$}{C*}-algebras}
\label{subsec:reduced-groupoid-algebras}

Let $\G$ be a locally compact Hausdorff \'{e}tale groupoid, and let $C_c(\G)$ denote the space of continuous compactly supported complex-valued functions on $\G$. For $f,g\in C_c(\G)$, define convolution and involution by
\[
    (f*g)(\gamma)
    =
    \sum_{\alpha\beta=\gamma}f(\alpha)g(\beta),
    \qquad
    f^*(\gamma)=\overline{f(\gamma^{-1})}.
\]
These operations make $C_c(\G)$ a $*$-algebra. Then the \emph{reduced groupoid $C^*$-algebra} $C_r^*(\G)$
is the completion of $C_c(\G)$ with respect to $\|f\|_r=\sup_{x\in \G^{(0)}}\|\lambda_x(f)\|$, where $\lambda_x:C_c(\G)\rightarrow \mathcal B(\ell^2(\G_x))$ is the regular representation defined by $\lambda_x(f)\xi=f*\xi$. It is well known that there is a C*-algebraic embedding $C_0(\G^{(0)})\rightarrow C_r^*(\G)$, and a faithful canonical conditional expectation $E:C_r^*(\G)\rightarrow C_0(\G^{(0)})$ satisfying $E(f)=f|_{\G^{(0)}}$.

\subsection{Tracial seminorms and ultrapowers}
\label{subsec:tracial-ultrapowers}

Now we record some definitions and notation related to traces on \(C^*\)-algebras (see \cite{castillejos2021nuclear,kopsacheilis2026uniform} for more details).
For a $C^*$-algebra $A$, we write $A_+$ for its positive cone and $A_+^1$ for the set of positive contractions. Moreover, let $T(A)$ denote its tracial state space, equipped with the weak-$*$ topology. For $a,b\in A$, we write $[a,b]$ for the commutator $ab-ba$.

Given a nonempty subset $K\subseteq T(A)$, define the seminorm on $A$ by
\[
    \|a\|_{2,K}
    =
    \sup_{\tau\in K}\tau(a^*a)^{1/2},
    \qquad a\in A.
\]
Now fix a free ultrafilter $\omega$ on $\mathbb N$ and let $\ell^\infty(\mathbb N,A)$ be the $C^*$-algebra of bounded sequences in $A$. Then the tracial ultrapower of $A$ relative to $K$ is the quotient
\[
    (A,K)^\omega
    \coloneqq
    \ell^\infty(\mathbb N,A)/\{
        (a_m)_{m=1}^\infty\in\ell^\infty(\mathbb N,A):
        \lim_{m\to\omega}\|a_m\|_{2,K}=0
    \}.
\]
When $K=T(A)$, we write $A^\omega\coloneqq(A,T(A))^\omega$ and $[(a_m)]\coloneqq[(a_m)_{m=1}^\infty]\in A^\omega$, and call $A^\omega$ the \emph{uniform tracial ultrapower}. Recall that if $A$ is separable, then $A^\omega$ is unital if and only if $T(A)$ is compact (see \cite[Proposition~1.11]{castillejos2021nuclear}). Moreover, we can regard $A$ as mapping into $A^\omega$
via constant sequences, and use the same
notation for an element and its constant-sequence image. In particular, we have $1_{A^\omega}=1_A$ if $A$ is separable and unital. 

For a tracial state $\tau_\omega$ on $A^\omega$, we say $\tau_\omega$ is a limit trace if it is induced by a sequence $(\tau_m)_{m=1}^\infty$ of tracial states on $A$, i.e., $\tau_\omega([(a_m)])=\lim_{m\to\omega}\tau_m(a_m)$. The set of limit traces on $A^\omega$ is denoted by $T_\omega(A)$.
For $z\in A^\omega$, set $\|z\|_{2,T_\omega(A)}=\sup_{\rho\in T_\omega(A)}\rho(z^*z)^{1/2}$.

From now on, let $A$ be a unital separable C*-algebra with $T(A)\neq \varnothing$, and let $D\subseteq A$ be a unital inclusion.
Let $T(A)|_D=\{\tau|_D:\tau\in T(A)\}\subseteq T(D)$. This is a nonempty weak-$*$ compact set, and the unital inclusion $D\subseteq A$ induces a $*$-homomorphism
\[
    \kappa:D^\omega\longrightarrow A^\omega,
    \qquad
    \kappa([(d_m)]_{D^\omega})=[(d_m)]_{A^\omega}.
\]
It is well-defined because $\|d\|_{2,T(A)|_D}\leq\|d\|_{2,T(D)}$ for $d\in D$, and we use the notation
\[
    D_A^\omega
    :=
    \kappa(D^\omega)
    =
    \operatorname{im}\bigl(
        \ell^\infty(\mathbb N,D)\longrightarrow A^\omega
    \bigr).
\]

\section{The groupoid small boundary property and uniform property $\Gamma$}
In this section, we recall the definition of the small boundary property and uniform property $\Gamma$ for sub-C*-algebras. Furthermore, we investigate the relationship between these two properties in the context of groupoid \(C^*\)-algebras. 
\subsection{The groupoid small boundary property}
The small boundary property provides a measure-theoretic analogue of zero-dimensionality: instead of requiring
a basis of clopen sets, one asks for a basis of open sets whose boundaries are null for a weak*-closed subset of
probability measures. The property was originally studied for group actions, and extends naturally to \'etale groupoids through their invariant measures on the unit space (see \cite{ma2026elementaryetalegroupoids} for more details). 

\begin{defn}\cite[Definition~3.1]{kopsacheilis2026uniform}\label{defn:K-small boundar property}
Let $X$ be a compact Hausdorff space and $K$ be a weak*-closed subset of the set $M(X)$ of regular Borel probability measures on $X$. We say $X$ has the $K$-small boundary property if the collection
\[
\{U\subseteq X~|~\text{$U$ is open and $\mu(\partial U)=0, \forall \mu\in K$}\}
\]
is a basis for the topology on $X$.
\end{defn}

To apply Definition~\ref{defn:K-small boundar property} to groupoids, we need the following notion.
\begin{defn}\label{defn:G-invariant measure for groupoid}
We say that a measure $\mu$ on the unit space of an \'{e}tale groupoid $\G$ is invariant if $\mu(r(U))=\mu(s(U))$ for any Borel measurable bisection $U$. Let $M(\G)$ denote the collection of all invariant regular Borel probability measures on $\G^{(0)}$.
\end{defn}

Then we record the groupoid small boundary property introduced in \cite{ma2026elementaryetalegroupoids}.
\begin{defn}\label{defn:groupoid small boundary property}
We say that an \'{e}tale groupoid $\G$ with a compact unit space has the groupoid small boundary property if $\G^{(0)}$ has the $M(\G)$-small boundary property.
\end{defn}

It is not hard to see that every étale Hausdorff groupoid with compact unit space is locally compact. In order to prove Theorem~\ref{thm:G0 has the relative uniform property gamma}, the remainder of this subsection is devoted to constructing a compact, metrizable, zero-dimensional continuous $\G$-space for a locally compact Hausdorff \'{e}tale groupoid $\G$ satisfying the groupoid small boundary property. We start with the following observation.

Every $\mu\in M(\G)$ determines a tracial state
\[
    \tau_\mu(a)
    =
    \int_{\G^{(0)}} E_{\G}(a)\,d\mu,
    \qquad a\in C_r^*(\G).
\]
Conversely, the restriction of every tracial state on $C_r^*(\G)$ to $C(\G^{(0)})$ is an invariant probability measure.
Thus, identifying states on $C(\G^{(0)})$ with measures,
\begin{equation}\label{eq:prelim-restricted-traces}
    T(C_r^*(\G))|_{C(\G^{(0)})}=M(\G).
\end{equation}
If $\G$ is principal, every tracial state factors through $E_{\G}$, and the map
\[
    M(\G)\longrightarrow T(C_r^*(\G)),
    \qquad
    \mu\longmapsto\tau_\mu
\]
is an affine homeomorphism.

\begin{lem}\label{lem:GSBP leads to zero boundary bisection basis for G}
Let $\G$ be a second countable, Hausdorff étale groupoid with compact unit space. If $M(\G)\neq\varnothing$ and $\G$ has the groupoid small boundary property, then there exists a countable basis $\mathcal{W}$ of precompact, open bisections for $\G$ such that $\mu(\partial D_W)=\mu(\partial R_W)=0$ for every $W\in \mathcal{W}$ and $\mu\in M(\G)$, where $D_W=s(W)$ and $R_W=r(W)$.
\end{lem}
\begin{proof}
Since $\G$ is second countable and has the groupoid small boundary property, there exists a countable open basis $\mathcal{U}$ for $\G^{(0)}$ such that
\[
    \mu(\partial U)=0
    \qquad
    (U\in\mathcal U,\ \mu\in M(\G)).
\]
Moreover, since $\G$ is second countable, locally compact Hausdorff \'{e}tale, we may choose a countable basis $\mathcal{V}$ of precompact, open bisections for $\G$. Now we let 
\[
\mathcal{W}=\{(s|_V)^{-1} (U)~|~V\in \mathcal{V}, U\in \mathcal{U}~\text{with}~\overline{U}\subseteq s(V)\}
\] and  $\theta_W$ denote the homeomorphism: $\theta_W\coloneqq r\circ (s|_W)^{-1} :D_W\rightarrow R_W$. It follows that $\mathcal{W}$ is a countable basis of precompact, open bisections for $\G$ and $\partial R_W=\theta_V (\partial D_W)$ for the corresponding $V\in \mathcal{V}$ with $W\subseteq V$ and $\overline{s(W)}\subseteq s(V)$, which implies that $\mu(\partial R_W)=\mu(\partial D_W)=0$ for all $W\in \mathcal{W}$ and $\mu\in M(\G)$.
\end{proof}

 Recall that for a family $\mathcal S$ of subsets of $\G^{(0)}$, the set
$\operatorname{Bool}(\mathcal S)$ is defined as the Boolean algebra generated by $\mathcal S$, using finite unions, finite intersections and complements relative to $\G^{(0)}$. With the notation and assumptions in Lemma~\ref{lem:GSBP leads to zero boundary bisection basis for G}, we define
\[
    \mathcal{B}_0
    =
    \operatorname{Bool}\bigl(
        \mathcal{U}
        \cup
        \{D_W,R_W:W\in\mathcal{W}\}
    \bigr),
\]
and recursively set
\[
    \mathcal B_{n+1}
    =
    \operatorname{Bool}\Bigl(
    \mathcal B_n
    \cup
    \{\theta_W(A\cap D_W):
        A\in\mathcal B_n,\ W\in\mathcal W\}
    \cup
    \{\theta_W^{-1}(A\cap R_W):
        A\in\mathcal B_n,\ W\in\mathcal W\}
    \Bigr).
\]
Finally, put $\mathcal B=\bigcup_{n=0}^{\infty}\mathcal B_n$ and we have the following lemma.

\begin{lem}\label{lem:property for mathcal{B}}
Suppose that $\G$ is a second countable, Hausdorff étale groupoid with compact unit space. If $M(\G)\neq\varnothing$ and $\G$ has the groupoid small boundary property, then with the notation above, $\mathcal{B}$ is countable, and for any $A\in \mathcal{B}$ we have that $\partial A$ is nowhere dense and satisfies that $\mu(\partial A)=0$ for all $\mu\in M(\G)$.
\end{lem}
\begin{proof}
   For any $A\in \mathcal{U}\cup\{D_W,R_W:W\in\mathcal{W}\}$, then $\mu(\partial A)=0$ for all $\mu\in M(\G)$ by definitions of $\mathcal{U}$ and $\mathcal{W}$, and $\partial A$ is nowhere dense because $A$ is open in $\G^{(0)}$. Moreover, since we have
\[
\partial(\G^{(0)}\setminus A)=\partial A,\quad \text{and}\quad\partial(A\cup B),\ \partial(A\cap B) \subseteq \partial A\cup\partial B,
\]
and for $W\in \mathcal{W}$, we have
\[
    \partial\bigl(\theta_W(A\cap D_W)\bigr)
    \subseteq
    \partial R_W
    \cup
    \theta_W(\partial A\cap D_W),
\]
it follows that for any $A\in \mathcal{B}$, we have $\partial A$ is nowhere dense and $\mu(\partial A)=0$ for all $\mu\in M(\G)$.
\end{proof}

\begin{prop}\label{prop:construction of compact metrizable zero-dimensional G-space}
Let $\G$ be a second countable, Hausdorff étale groupoid with compact unit space. If $M(\G)\neq\varnothing$ and $\G$ has the groupoid small boundary property, then there exists a compact metrizable zero-dimensional $\G$-space $Y$ with surjective anchor map
\[
\pi:Y\longrightarrow \G^{(0)}
\]
and a dense $\G$-invariant Borel subset $X_0 \subseteq \G^{(0)}$ such that
\[
\mu(X_0)=1\qquad\text{for every }\mu\in M(\G),
\]
and the restriction $\pi:\pi^{-1}(X_0)\longrightarrow X_0$ is a homeomorphism. In particular, $\pi$ has singleton fibres almost everywhere with respect to every $\G$-invariant probability measure:
\[
\mu\bigl(\{x\in \G^{(0)}:|\pi^{-1}(x)|>1\}\bigr)=0
\qquad(\mu\in M(\G)).
\]
\end{prop}
\begin{proof}
Let $\mathcal{U},\mathcal{V},\mathcal{W},\mathcal{B}$ be as defined in Lemma~\ref{lem:GSBP leads to zero boundary bisection basis for G} and Lemma~\ref{lem:property for mathcal{B}}. 
Now let $N=\bigcup_{A\in\mathcal B}\partial A$ and $X_0=\G^{(0)}\setminus r(s^{-1}(N))$, then $X_0$ is $\G$-invariant and $A\cap X_0$ is clopen in $X_0$ for all $A\in \mathcal{B}$. Moreover, since $r(s^{-1}(N))=\bigcup_{W\in\mathcal W} \theta_W(N\cap D_W)$ and $\theta_W$ is a homeomorphism, hence $r(s^{-1}(N))$ is meagre, Borel, and $\mu(r(s^{-1}(N)))=0$ for all $\mu\in M(\G)$. Since $\G^{(0)}$ is compact Hausdorff, the Baire category theorem implies that $X_0$ is dense in $\G^{(0)}$.

Consider the C*-algebra $B=C^\ast\left(
1_{A\cap X_0}:A\in\mathcal B\right)\subseteq \ell^\infty (X_0)$, and let $Y=\operatorname{Spec}(B)$. Since $B$ is unital and commutative, $Y$ is compact. Moreover, since $\mathcal{B}$ is countable, we can define a continuous and injective map $\phi:Y\rightarrow \{0,1\}^{\mathbb{N}}$ by $\phi(\chi)=(\chi(1_{A\cap X_0}))_{A\in \mathcal{B}}$, which implies that $Y$ is homeomorphic to a closed subspace of $\{0,1\}^{\mathbb{N}}$ because $\{0,1\}^{\mathbb{N}}$ is Hausdorff and $Y$ is compact. Since $\{0,1\}^{\mathbb{N}}$ is metrizable and zero-dimensional, $Y$ also has these properties.

To construct the surjective anchor map $\pi:Y\rightarrow \G^{(0)}$, notice that for $f\in C(\G^{(0)})$, we have $f|_{X_0}\in B$. Indeed, since $\G^{(0)}$ is compact, choosing a finite cover by members of $\mathcal{U}$ on which $f$ has small oscillation can lead to uniform step-function approximations to $f|_{X_0}$. It is easy to check that the map $\tau:C(\G^{(0)})\rightarrow B$ defined by $\tau(f)=f|_{X_0}$ is a $\ast$-homomorphism. Moreover, $\tau$ is injective because $X_0$ is dense in $\G^{(0)}$. Now fix $\chi\in Y$, then $\chi\circ\tau\in \text{Spec}(C(\G^{(0)}))$. Since $\G^{(0)}$ is compact Hausdorff, there exists $x\in \G^{(0)}$ such that $\chi(\tau(f))=f(x)$ for $f\in C(\G^{(0)})$. Define $\pi(\chi)=x$, then for $f\in C(\G^{(0)})$ and $\chi\in Y$, we have $f(\pi(\chi))= \chi(\tau(f))=\widehat{\tau(f)}(\chi)$, which implies that $f\circ \pi$ is continuous on $Y$ for any $f\in C(\G^{(0)})$. Therefore, the map $\pi:Y\rightarrow \G^{(0)}$ is continuous. On the other hand, let $\text{ev}:X_0\rightarrow Y$ be given by $\text{ev}(x) (f)=f(x)$ for $f\in B$. Then $\pi\circ\text{ev}(x)=x$ and hence $X_0\subseteq \pi(Y)$. Since $X_0$ is dense in $\G^{(0)}$ and $\pi(Y)$ is closed, $\pi$ is surjective. Furthermore, we claim that $\text{ev}(X_0)$ is dense in $Y$. Indeed, if there exists $y\in Y\setminus \overline{\text{ev}(X_0)}$. Since $Y$ is compact Hausdorff, there exists $h\in C(Y)$ such that $h|_{\overline{\text{ev}(X_0)}}=0$ and $h(y)=1$. Since $B\cong C(Y)$, there exists $b\in B$ such that $b(x)=\text{ev}(x)(b)=\hat{b}(\text{ev}(x))=h(\text{ev}(x))$ for any $x\in X_0$, which implies that $b(x)=0$ for any $x\in X_0$. Then $h=0$, which is a contradiction.

To show that $\pi:\pi^{-1}(X_0)\rightarrow X_0$ is a homeomorphism. Fix $x\in X_0$ and $A\in \mathcal{B}$, then $x\notin \partial A$. Hence there exists an open neighborhood $U$ of $x$ such that $1_{A\cap X_0}|_{U\cap X_0}=1_{A\cap X_0}(x)=c$, where $c\in \{0,1\}$. Since $\G^{(0)}$ is compact Hausdorff, there exists $g\in C(\G^{(0)})$ such that $g(x)=1$, $\text{supp} (g)\subseteq U$ and $0\leq g\leq 1$. Then for $y\in \pi^{-1}(x)$, we have
\[
y(\tau(g))=g(\pi(y))=g(x)=1.
\]
On the other hand, since $1_{A\cap X_0} \tau(g)=c\tau(g)$, we have $y(\tau(g))y(1_{A\cap X_0})=cy(\tau(g))$. Hence $y(1_{A\cap X_0})=c=1_{A\cap X_0}(x)$, which implies that $\pi^{-1}(x)$ is unique.

Now we only need to show that $Y$ is a continuous $\G$-space. Fix $W\in \mathcal{W}$, since $X_0$ is $\G$-invariant and $\theta_W^{-1}(R_W\cap A)\in \mathcal{B}$ for any $A\in \mathcal{B}$, the homeomorphism $\theta_W:D_W\rightarrow R_W$ induces a $\ast$-isomorphism $\alpha_W:1_{R_W\cap X_0}B\rightarrow 1_{D_W\cap X_0}B$ given by $\alpha_W(b)=b\circ \theta_W$ for $b\in 1_{R_W\cap X_0}B$, therefore provides a homeomorphism between the clopen subsets
\[
\widehat{\theta}_W:\widehat{D_W}\rightarrow \widehat{R_W} \qquad \text{given by}\qquad \widehat{\theta}_W(y)(b)=y(\alpha_W(1_{R_W\cap X_0}b)),
\]
where $\widehat{D_W}=\{y\in Y~|~y(1_{D_W\cap X_0})=1\}$. It is easy to check that $\pi^{-1}(D_W)\subseteq \widehat{D_W}$. Moreover, we claim that $\pi(\widehat{\theta}_W(y))=\theta_W(\pi(y))$ for $y\in \pi^{-1}(D_W)$ and then get an induced homeomorphism $\widetilde{\theta}_W :\pi^{-1}(D_W)\rightarrow \pi^{-1}(R_W)$. Indeed, for $x\in D_W\cap X_0$ and $b\in B$ we have 
\[
\begin{aligned}
\widehat\theta_W(\text{ev}(x))(b)
&=\text{ev}(x)\bigl(\alpha_W(1_{R_W\cap X_0}b)\bigr)\\
&=\alpha_W(1_{R_W\cap X_0}b)(x)\\
&=(1_{R_W\cap X_0}b)(\theta_W(x))\\
&=b(\theta_W(x))=\text{ev}(\theta_W(x))(b),
\end{aligned}
\]
hence $\pi(\widehat\theta_W(\text{ev}(x)))=\pi(\text{ev}(\theta_W(x)))=\theta_W(x)=\theta_W(\pi(\text{ev}(x)))$, which implies that $\pi(\widehat{\theta}_W(y))=\theta_W(\pi(y))$ for $y\in \pi^{-1}(D_W)$ because $\text{ev}(X_0\cap D_W)$ is dense in $\pi^{-1}(D_W)$.

Now for $\gamma\in \G$ and $y\in Y$ with $s(\gamma)=\pi(y)$, we can choose $W\in \mathcal{W}$ such that $\gamma\in W$, and define
\[
\gamma\cdot y=\widetilde{\theta}_W (y).
\]
We claim that this is well defined. Indeed, if there exists another open bisection $W'$ containing $\gamma$, then let $V=W\cap W'$ and we have that $V$ is an open bisection, $s(\gamma)\in s(V)$, and $\theta_W|_{s(V)}=\theta_{W'}|_{s(V)}$. Then for any $x\in X_0\cap s(V)$, we have 
\[
\widetilde\theta_W(\text{ev}(x))=\text{ev}(\theta_W(x))=\text{ev}(\theta_{W'}(x))=\widetilde\theta_{W'}(\text{ev}(x)),
\]
 which implies that $\widetilde{\theta}_W (y)=\widetilde{\theta}_{W'} (y)$ because the subset $\text{ev}(X_0)\cap \pi^{-1}(s(V))$ is dense in $\pi^{-1}(s(V))$ and $y\in \pi^{-1}(s(V))$. Similarly, the multiplication and unit axioms follow by the same density and continuity argument, since they hold on the invariant dense subset \(\text{ev}(X_0)\). Finally, we need to show that the map
\[
a:\G\,{}_s\!\times_\pi Y\longrightarrow Y,
\qquad(\gamma,y)\longmapsto\gamma\cdot y,
\]
is continuous, where $\G\,{}_s\!\times_\pi Y$ is equipped with the subspace topology inherited from $\G\times Y$. Fix an open bisection $W$, consider the open set $P_W=\{(\gamma,y):\gamma\in W,\ s(\gamma)=\pi(y)\}$. Since $\pi$ is continuous, we have a homeomorphism
\[
\Psi_W:\pi^{-1}(s(W))\longrightarrow P_W, \Psi_W(y)=\bigl((s|_W)^{-1}(\pi(y)),\,y\bigr),
\]
which implies that $a$ is continuous because $a|_{P_W}
=\widetilde\theta_W\circ\Psi_W^{-1}$. Since these sets $P_W$ form an open cover of $\G\,{}_s\!\times_\pi Y$, we finish the proof.
\end{proof}

\subsection{Uniform property $\Gamma$}
The uniform property $\Gamma$ expresses the existence of central sequences that divide traces uniformly into equal parts (see \cite{kopsacheilis2026uniform} for more details). In the groupoid setting, we consider the canonical inclusion $C(\G^{(0)})\subseteq C_r^*(\G)$. This formulation allows us to relate tracial
regularity of the inclusion to the groupoid small boundary property.

\begin{defn}\label{defn:uniform property Gamma for subalgebra}
Let $(D\subseteq A)$ be a sub-C*-algebra with $A$ separable and $T(A)$ nonempty and compact. We say that $D\subseteq A$ has uniform property $\Gamma$ if the sub-C*-algebra $(\kappa(D^\omega)\subseteq A^\omega)$ is unital and if for any $n\in \N$ there exists a partition of unity of $A^\omega$ consisting of projections $q_1,\ldots,q_n\in \kappa(D^\omega)\cap A'$, such that 
\[
\tau(q_i a)=\frac{1}{n}\tau(a) \qquad (\tau\in T_\omega(A),\ a\in D,\ i=1,\ldots,n).
\]
\end{defn}

In the rest of this subsection, we first show that the $\G$-space $Y$ in Proposition~\ref{prop:construction of compact metrizable zero-dimensional G-space} satisfies $C(Y)\subseteq C_r^* (\G\ltimes Y)$ has uniform property $\Gamma$, and then show that this property passes from the inclusion $C(Y)\subseteq C_r^*(\G\ltimes Y)$ to the inclusion $C(\G^{(0)})\subseteq C_r^*(\G)$. Therefore, we can show that the groupoid small boundary property of $\G$ implies uniform property $\Gamma$ of $C(\G^{(0)})\subseteq C_r^*(\G)$. We start with the following result.

\begin{prop}\label{prop:with G minimal, Y have relative uniform property gamma}
Under the hypotheses of Proposition~\ref{prop:construction of compact metrizable zero-dimensional G-space}, suppose additionally that $\G$ is minimal, principal, topologically amenable and $\G^{(0)}$ is infinite. Then the $\G$-space \(Y\) constructed therein satisfies that $C(Y)\subseteq C_r^\ast(\G\ltimes Y)$ has uniform property $\Gamma$.
\end{prop}
\begin{proof}
Let $Y$ be as constructed in Proposition~\ref{prop:construction of compact metrizable zero-dimensional G-space}. We claim that $Y$ is a Cantor space. It suffices to show that $Y$ has no isolated points. Indeed, if $y\in Y$ is an isolated point, then $y=\text{ev}(x)$ for some $x\in X_0$ because $\text{ev}(X_0)$ is dense in $Y$. Since $\text{ev}:X_0\rightarrow \pi^{-1}(X_0)$ is a homeomorphism, $x$ is an isolated point in $X_0$, which implies that there exists an open set $U\subseteq \G^{(0)}$ such that $U\cap X_0=\{x\}$. Since $\G^{(0)}$ is Hausdorff, $U\setminus \{x\}$ is open. Moreover, since $X_0$ is dense in $\G^{(0)}$, $x$ is an isolated point in $\G^{(0)}$. Since $\G$ is \'{e}tale, each point in the orbit $\G\cdot x$ is isolated. It follows that $\G^{(0)}\setminus \G\cdot x$ is $\G$-invariant and closed, then $\G\cdot x=\G^{(0)}$ because $\G$ is minimal. However, $\G^{(0)}$ is compact infinite, which is a contradiction. To apply \cite[Theorem~1]{elek2026almost} to the associated semidirect product groupoid $\G\ltimes Y$, it suffices to show that $\G\ltimes Y$ is ample and minimal because $\G$ is second countable, Hausdorff, principal, topologically amenable and $Y$ is compact, Hausdorff. Since $\G\ltimes Y$ is \'{e}tale and $Y$ is zero-dimensional, $\G\ltimes Y$ is ample. Moreover, let $F\subseteq Y$ be a nonempty, $\G\ltimes Y$-invariant closed subset, then $\pi(F)=\G^{(0)}$ because $\G$ is minimal, which implies that the dense subset $\pi^{-1}(X_0)\subseteq F$. Therefore, $Y=F$. Since $Y$ is a $\G$-space, every \(\mu\in M(\G)\) lifts to a $\G\ltimes Y$-invariant probability measure via $\pi$, which implies that $M(\G\ltimes Y)\neq \varnothing$. Then by \cite[Theorem~1]{elek2026almost} we have that $\G\ltimes Y$ is almost finite, and hence it is almost finite in measure.
Now let 
\[
    D:=C(Y)\qquad\text{and}\qquad A:=C_r^*(\G\ltimes Y)
\]
Moreover, $A$ is separable and unital, and its tracial state space $T(A)$ is nonempty and compact.

We use the diagonal witnesses constructed in the proof of \cite[Theorem~6.6]{ma2021fiberwise}. More precisely, that proof yields the following:
for every $n\geq 2$, every finite subset $F\subseteq A$, and every $\varepsilon>0$, there exist pairwise
orthogonal positive contractions $g_1,\ldots,g_n\in D$ such that
\begin{equation}\label{eq:relative-gamma-local-centrality}
    \|[g_i,a]\|<\varepsilon
    \qquad (a\in F,\ i=1,\ldots,n),
\end{equation}
and
\begin{equation}\label{eq:relative-gamma-local-splitting}
    \sup_{\tau\in T(A)}
    \left|
        \tau(g_i a)-\frac{1}{n}\tau(a)
    \right|
    <\varepsilon
    \qquad (a\in F,\ i=1,\ldots,n).
\end{equation}

Fix a free ultrafilter $\omega$ on $\mathbb N$ and an integer $n\geq 2$. Since $A$ is separable, there exists an increasing sequence of finite subsets
$F_m\subseteq A$ such that
\[
    1_A\in F_m,
    \qquad
    \overline{\bigcup_{m=1}^{\infty}F_m}=A.
\]
For each $m$, apply the preceding construction with $F=F_m$ and $\varepsilon=1/m$ to obtain pairwise
orthogonal positive contractions $g_{1,m},\ldots,g_{n,m}\in D$.
Now we have
\[
    D_A^\omega
    :=
    \operatorname{im}\bigl(
        \ell^\infty(\mathbb N,D)\longrightarrow A^\omega
    \bigr),
    \qquad
    p_i\coloneqq[(g_{i,m})_{m=1}^{\infty}]
    \in D_A^\omega.
\]

Then by \eqref{eq:relative-gamma-local-centrality}
and density, for every $a\in A$ we have $\lim_{m\to\infty}\|[g_{i,m},a]\|=0$.
Therefore, $p_i\in D_A^\omega\cap A'$. Moreover, since $g_{i,m}g_{j,m}=0$ whenever $i\neq j$, we also have $p_ip_j=0$ for $i\neq j$.

We next show that $\sum_{i=1}^n p_i=1$.
Set $s_m=\sum_{i=1}^n g_{i,m}$.
Then pairwise orthogonality implies that $0\leq s_m\leq 1_A$. Since $1_A\in F_m$,
\eqref{eq:relative-gamma-local-splitting} gives
\[
    0\leq\tau(1_A-s_m)\leq\frac{n}{m}
    \qquad (\tau\in T(A)).
\]
It follows that
\[
\begin{aligned}
    \|1_A-s_m\|_{2,T(A)}^2
    &=
    \sup_{\tau\in T(A)}\tau((1_A-s_m)^2)\\
    &\leq
    \sup_{\tau\in T(A)}\tau(1_A-s_m)\\
    &\leq\frac{n}{m}.
\end{aligned}
\]
Hence $\sum_{i=1}^n p_i=1_{A^\omega}$, which also implies that $p_i=p_i\sum_{j=1}^n p_j=p_i^2$.
As each $p_i$ is positive, the elements
$p_1,\ldots,p_n$ are pairwise orthogonal projections.

Finally, by
\eqref{eq:relative-gamma-local-splitting}
and density, for every $d\in D$ we have
\begin{equation}\label{eq:relative-gamma-uniform-splitting}
    \lim_{m\to\infty}
    \sup_{\tau\in T(A)}
    \left|
        \tau(g_{i,m}d)-\frac{1}{n}\tau(d)
    \right|
    =0.
\end{equation}
Indeed, the error incurred by replacing $d$ with $a\in\bigcup_m F_m$ is at most
$(1+1/n)\|d-a\|$, uniformly over $m$ and $\tau$, and we can use density to let $\|d-a\|\to 0$.

Let $\tau_\omega\in T_\omega(A)$ be represented by a sequence $(\tau_m)_{m=1}^{\infty}$ in $T(A)$, so that
\[
    \tau_\omega([(a_m)])
    =
    \lim_{m\to\omega}\tau_m(a_m).
\]
For every $d\in D$,
\eqref{eq:relative-gamma-uniform-splitting} yields
\[
\begin{aligned}
    \tau_\omega(p_i d)
    &=
    \lim_{m\to\omega}\tau_m(g_{i,m}d)\\
    &=
    \frac{1}{n}\lim_{m\to\omega}\tau_m(d)\\
    &=
    \frac{1}{n}\tau_\omega(d).
\end{aligned}
\]
We have therefore obtained pairwise orthogonal projections $p_1,\ldots,p_n\in D_A^\omega\cap A'$ with $\sum_{i=1}^n p_i=1_{A^\omega}$, satisfying $\tau_\omega(p_i d)=\frac{1}{n}\tau_\omega(d)$ for any $d\in D$ and $\tau_\omega\in T_\omega(A)$.
Since $n\geq 2$ was arbitrary and for $n=1$ we can let $p_1=1_{A^\omega}$, the inclusion $D\subseteq A$ has relative uniform property $\Gamma$.
\end{proof}

The following lemma enables us to obtain projections in $C_r^*(\G)^\omega$ by pulling back projections in $C_r^*(\G\ltimes Y)^\omega$.
\begin{lem}\label{lem:definition of oita omega unital *-homomorphism}
Under the hypotheses of Proposition~\ref{prop:construction of compact metrizable zero-dimensional G-space}, suppose additionally that $\G$ is minimal, principal, topologically amenable and $\G^{(0)}$ is infinite. The $\G$-space \(Y\) constructed therein induces a unital injective $\ast$-homomorphism $\iota^\omega:C_r^*(\G)^\omega\longrightarrow C_r^*(\G\ltimes Y)^\omega$.
\end{lem}
\begin{proof}
Let $Y, X_0,\pi,\text{ev}$ be as constructed in Proposition~\ref{prop:construction of compact metrizable zero-dimensional G-space}, and let
\[
    A=C_r^*(\G),\qquad D=C(\G^{(0)}),
    \qquad
    \widetilde A=C_r^*(\G\ltimes Y),\qquad
    \widetilde D=C(Y).
\]
We first establish the correspondence between invariant measures.

Since $\text{ev}:X_0\rightarrow Y$ is continuous, $\G$-equivariant, and $X_0$ is $\G$-invariant and Borel, for $\mu\in M(\G)$, we can define a $\G\ltimes Y$-invariant regular Borel probability measure $\nu_\mu$ on $Y$ by $\nu_\mu=\text{ev}_*(\mu|_{X_0})$. Moreover, we have $\pi_*\nu_\mu=\mu$ because $\pi\circ\text{ev}=\text{id}_{X_0}$ and $\mu(X_0)=1$.

Conversely, if $\nu\in M(\G\ltimes Y)$, then we have $\pi_*\nu\in M(\G)$.
Indeed, for an open bisection $W\subseteq \G$, the partial homeomorphism $\widetilde{\theta}_W$ maps $\pi^{-1}(s(W))$ onto $\pi^{-1}(r(W))$, so invariance of $\nu$ gives $(\pi_*\nu)(s(W))=(\pi_*\nu)(r(W))$, which implies that $\pi_*\nu\in M(\G)$.
Then we have $\nu(\pi^{-1}(X_0))=\pi_*\nu(X_0)=1$.
Since $\pi$ is a homeomorphism from $\pi^{-1}(X_0)$ onto $X_0$, this forces $\nu=\nu_{\pi_\ast \nu}$. Thus pushforward induces a bijection
\begin{equation}\label{eq:descent-measure-bijection}
    \pi_*:M(\G\ltimes Y)\longrightarrow M(\G).
\end{equation}

Since $\G$ is principal, so is $\G\ltimes Y$. Consequently by \cite[Proposition~3.4]{li2024tracial}, every tracial state on either $A$ or $\widetilde{A}$ factors through its canonical conditional expectation. Writing
\[
    E:A\longrightarrow D,
    \qquad
    \widetilde{E}:\widetilde A\longrightarrow\widetilde D,
\]
we therefore have
\[
    T(A)=\{\tau_\mu=\mu\circ E:\mu\in M(\G)\},\qquad  T(\widetilde A)
    =
    \{\widetilde\tau_\nu=\nu\circ \widetilde{E}:\nu\in M(\G\ltimes Y)\}.
\]

Since $Y$ is compact, the projection $\G\ltimes Y\rightarrow \G$ is proper, which implies that we can define a map
\[
\iota:C_c(\G)\rightarrow C_c(\G\ltimes Y) \qquad \text{by}\qquad \iota(f)(\gamma,y)=f(\gamma).
\]
Moreover, for each $y\in Y$, the bijection
\[
    (\G\ltimes Y)_y\longrightarrow \G_{\pi(y)},
    \qquad
    (\gamma,y)\longmapsto\gamma
\]
identifies the regular representation of $\iota(f)$ at $y$ with that of $f$ at $\pi(y)$, then $\iota$ extends to a unital injective $\ast$-homomorphism $\iota:A\longrightarrow\widetilde A$ because $\pi$ is surjective. Then by definition we have $\iota(f)=f\circ\pi$ for $f\in C(\G^{(0)})$, and the canonical expectations satisfy $\widetilde{E}(\iota(f))=E(f)\circ\pi$ for $f\in A$.
Hence, whenever $\pi_*\nu=\mu$, we have $\widetilde\tau_\nu(\iota(f))=\tau_\mu(f)$ for $f\in A$. Then by \eqref{eq:descent-measure-bijection}, we have $\|\iota(f)\|_{2,T(\widetilde A)}=\|f\|_{2,T(A)}$ for $f\in A$.

Fix a free ultrafilter $\omega$ on $\mathbb N$, then the map
\[
    \iota^\omega:A^\omega\longrightarrow\widetilde A^\omega,
    \qquad
    \iota^\omega([(f_m)])=[(\iota(f_m))]
\]
is a well-defined unital injective $*$-homomorphism. 
\end{proof}

Now we are ready to prove the main theorem of this section.
\begin{thm}\label{thm:G0 has the relative uniform property gamma}
Let $\G$ be a second countable, Hausdorff, minimal, principal, topologically amenable \'{e}tale groupoid with compact infinite unit space $\G^{(0)}$. If $M(\G)\neq\varnothing$ and $\G$ has the groupoid small boundary property, then
$\bigl(C(\G^{(0)})\subseteq C_r^*(\G)\bigr)$ has the relative uniform property $\Gamma$. 
\end{thm}
\begin{proof}
Let $Y, X_0,\pi,\text{ev}$ be as constructed in Proposition~\ref{prop:construction of compact metrizable zero-dimensional G-space}, and let
\[
    A=C_r^*(\G),\qquad D=C(\G^{(0)}),
    \qquad
    \widetilde A=C_r^*(\G\ltimes Y),\qquad
    \widetilde D=C(Y).
\]
Fix a free ultrafilter $\omega$ on $\mathbb N$, let $\iota$, $\iota^\omega$ be defined in Lemma~\ref{lem:definition of oita omega unital *-homomorphism}.

We first claim that, for every $g\in C(Y)$ with $0\leq g\leq1$ and every $\varepsilon>0$, there exists $f\in C(\G^{(0)})$ with $0\leq f\leq1$ such that
\begin{equation}\label{eq:descent-diagonal-approximation}
    \sup_{\nu\in M(\G\ltimes Y)}
    \|g-f\circ\pi\|_{2,\nu}<\varepsilon.
\end{equation}
Let $\eta,\delta>0$ such that
$\eta^2+\delta<\varepsilon^2$.
Since $Y$ is compact and zero-dimensional, there exists a finite clopen partition $Y=V_1\sqcup\cdots\sqcup V_N$ and numbers $c_1,\ldots,c_N\in[0,1]$ such that $\left\|g-\sum_{j=1}^N c_j1_{V_j}\right\|<\eta$. 

Let $F=\bigcup_{j\neq k}\bigl(\pi(V_j)\cap\pi(V_k)\bigr)$. The set $F$ is compact because $\G^{(0)}$ is compact Hausdorff and each $\pi(V_j)$ is compact. Moreover, by construction of $F$, each point of $F$ has at least two preimages under $\pi$, so $F\subseteq \G^{(0)}\setminus X_0$, which implies that
\[
    \mu(F)=0
    \qquad(\mu\in M(\G)).
\]

Now we claim that there exists an open neighbourhood $O$ of $F$ such that $\sup_{\mu\in M(\G)}\mu(O)<\delta$. Indeed, choose continuous functions $f_l:\G^{(0)}\to[0,1]$ decreasing pointwise to $1_F$, then the continuous functions
\[
    M(\G)\ni\mu\longmapsto\int_{\G^{(0)}} f_l\,d\mu
\]
decrease pointwise to zero by Lebesgue's dominated convergence theorem.
Since $M(\G)$ is compact, Dini's theorem provides uniform convergence, which implies that for open sets $O_l\coloneqq\{x\in \G^{(0)}~|~f_l(x)>\frac{1}{2}\}$, there exists sufficiently large $l_1$ such that $\sup_{\mu\in M(\G)} \mu(O_{l_1})<\delta$. Then we take $O=O_{l_1}$. Moreover, if $F=\varnothing$, we may simply take $O=\varnothing$. Since $\G^{(0)}$ is compact Hausdorff, and the compact sets $K_j=\pi(V_j)\setminus O$ for $j=1,\ldots,N$ are pairwise disjoint and cover $\G^{(0)}\setminus O$, there exist functions $u_j\in C(\G^{(0)})$ such that
\[
    0\leq u_j\leq1,\qquad
    u_j|_{K_j}=1,\qquad
    u_ju_k=0\quad(j\neq k).
\]
Let $f=\sum_{j=1}^N c_ju_j$. Then $0\leq f\leq1$. For $y\in V_j\setminus\pi^{-1}(O)$, we have $f(\pi(y))=c_j$, and hence $|g(y)-f(\pi(y))|<\eta$. Therefore, for any $\nu\in M(\G\ltimes Y)$, we have
\[
\begin{aligned}
    \|g-f\circ\pi\|_{2,\nu}^2
    &\leq\eta^2+\nu(\pi^{-1}(O))\\
    &=\eta^2+(\pi_*\nu)(O)\\
    &<\eta^2+\delta
    <\varepsilon^2.
\end{aligned}
\]
This proves \eqref{eq:descent-diagonal-approximation}. Let $D_A^\omega=\operatorname{im}\bigl(\ell^\infty(\mathbb N,D)\to A^\omega\bigr)$, and define $\widetilde D_{\widetilde A}^\omega$ analogously. Now fix $n\geq2$. Since $\widetilde D\subseteq \widetilde A$ has the relative uniform property $\Gamma$ by Proposition~\ref{prop:with G minimal, Y have relative uniform property gamma}, there exist pairwise orthogonal projections $q_1,\ldots,q_n\in\widetilde D_{\widetilde A}^\omega\cap\widetilde A'$ such that $\sum_{i=1}^n q_i=1$ and $\sigma(q_i d')=\frac1n\sigma(d')$ for $d'\in\widetilde D,\ 
        \sigma\in T_\omega(\widetilde A)$.

For each $i$, choose positive contractions
$g_{i,m}\in\widetilde D$ representing $q_i$, then by \eqref{eq:descent-diagonal-approximation} we can choose positive contractions $f_{i,m}\in D$ such that
\[
    \|g_{i,m}-\iota(f_{i,m})\|_{2,T(\widetilde A)}
    <1/m.
\]
Set $p_i=[(f_{i,m})]\in D_A^\omega$, then $\iota^\omega(p_i)=q_i$.
Since $\iota^\omega$ is an injective $*$-homomorphism, the projection and orthogonality relations for the $q_i$
imply
\[
    p_i=p_i^*=p_i^2,\qquad
    p_ip_j=0\quad(i\neq j),\qquad
    \sum_{i=1}^n p_i=1.
\]
Moreover, for every $f\in A$, we have $\iota^\omega([p_i,f])=[q_i,\iota(f)]=0$.
Injectivity of $\iota^\omega$ implies that $p_i\in D_A^\omega\cap A'$.

Finally, let $\tau\in T_\omega(A)$.
Choose $\mu_m\in M(\G)$ such that $\tau([(f_m)])=\lim_{m\to\omega}\tau_{\mu_m}(f_m)$. For each $m$, let $\nu_m\in M(\G\ltimes Y)$ be the unique measure
satisfying $\pi_*\nu_m=\mu_m$, then the sequence $(\widetilde\tau_{\nu_m})$ defines $\sigma\in T_\omega(\widetilde A)$. Since $\widetilde\tau_{\nu_m}(\iota(f))=\tau_{\mu_m}(f)$ for $f\in A$, we have $\sigma\circ \iota^\omega=\tau$.
For every $d\in D$, we therefore obtain
\[
\begin{aligned}
    \tau(p_i d)
    &=
    \sigma\bigl(\iota^\omega(p_i d)\bigr)\\
    &=
    \sigma(q_i \iota(d))\\
    &=
    \frac1n\sigma(\iota(d))\\
    &=
    \frac1n\tau(d).
\end{aligned}
\]
Therefore, $D\subseteq A$ has the relative uniform property $\Gamma$.
\end{proof}

\section{Complemented partitions of unity}

Complemented partitions of unity (CPoU) provide a framework for combining local tracial estimates using projections in a tracial ultrapower (see \cite{kopsacheilis2026uniform} for more details). In our setting, CPoU serves as an intermediate property in proving the converse of Theorem~\ref{thm:G0 has the relative uniform property gamma}, namely that uniform property $\Gamma$ implies the groupoid small boundary property. We first recall the following notions.
\begin{defn}\label{defn:CPoU for subalgebra}
Let $(D\subseteq A)$ be a sub-C*-algebra, with $A$ separable and $T(A)$ nonempty and compact. We say that $(D\subseteq A)$ has complemented partitions of unity (CPoU) if the sub-C*-algebra $(\kappa(D^\omega)\subseteq A^\omega)$ is unital and if for any $\|\cdot\|_{2,T_\omega(A)}$-separable subset $S$ of $A^\omega$, for any $a_1,\ldots,a_n\in D_+$ and $\delta>0$ satisfying
\[
\sup_{\tau\in T(A)} \min\{\tau(a_1),\ldots,\tau(a_n)\}<\delta,
\]
there exists a partition of unity of $A^\omega$ consisting of projections $p_1,\ldots,p_n\in \kappa(D^\omega)\cap S'$ such that 
\[
\tau(a_i p_i)\leq \delta\tau(p_i),\ \tau\in T_\omega (A),\ i=1,\ldots,n.
\]
\end{defn}

An analogous remark applies to the following notion, which is weaker than CPoU and plays a technical role in the proof of our main result (see Theorem~\ref{thm: weak CPOU of groupoid C*-algebra}, Theorem~\ref{thm:our main result for equivalence of GSBP}).
\begin{defn}\label{defn:weak CPoU for subalgebra}
Let $(D\subseteq A)$ be a sub-C*-algebra, with $A$ separable and $T(A)$ nonempty and compact. We say that $(D\subseteq A)$ has weak CPoU if the sub-C*-algebra $(\kappa(D^\omega)\subseteq A^\omega)$ is unital and if for any $\|\cdot\|_{2,T_\omega(A)}$-separable subset $S$ of $A^\omega$, for any $a_1,\ldots,a_n\in D_+$ and $\delta>0$ satisfying
\[
\sup_{\tau\in T(A)} \min\{\tau(a_1),\ldots,\tau(a_n)\}<\delta,
\]
and any positive contraction $q\in \kappa(D^\omega)\cap A'$ with $\tau(q)>0$ for all $\tau\in T_\omega(A)$, there exist positive contractions $e_1,\ldots,e_n\in \kappa(D^\omega)\cap S'$ such that 
\[
\sum_{i=1}^n e_i=1_{A^\omega}~\text{and}~\tau(a_i e_i q)\leq \delta\tau(e_i q)\qquad (\tau\in T_\omega(A),\ i=1,\ldots,n).
\]
\end{defn}

The following theorem establishes weak CPoU for the inclusion $C(\G^{(0)})\subseteq C_r^*(\G)$ and recovers \cite[Theorem~5.1]{kopsacheilis2026uniform} as a special case by considering transformation groupoids. Our proof draws in part on the proof of \cite[Theorem~5.2]{kopsacheilis2026uniform} and removes the amenability assumption in \cite[Theorem~5.1]{kopsacheilis2026uniform}.
\begin{thm}\label{thm: weak CPOU of groupoid C*-algebra}
Let $\G$ be a second countable, Hausdorff
\'etale groupoid with compact unit space.
If $M(\G)\neq\varnothing$, then the inclusion
\[
    C(\G^{(0)})\subseteq C_r^*(\G)
\]
has weak complemented partitions of unity.
\end{thm}

\begin{proof}
Fix a free ultrafilter $\omega$ on $\mathbb N$, set
\[
    A=C_r^*(\G),\qquad D=C(\G^{(0)}),
\]
and let $E\colon A\to D$ be the canonical conditional expectation.
Since $\G$ is second countable, locally compact Hausdorff \'{e}tale with compact unit space, the algebra $A$ is separable, and the inclusion $D_A^\omega\subseteq A^\omega$ is unital.
Moreover, $T(A)$ is nonempty because every $\mu\in M(\G)$ induces a tracial state $\mu\circ E$ on $A$.

We first record the properties of $E$ needed below. Recall that the normalizer of $D$ in $A$ is $N_A(D)=\{v\in A:vDv^*\subseteq D,\ v^*Dv\subseteq D\}$. Define
\[
    \mathcal N_0
    =
    \bigcup_{\substack{U\subseteq \G\\
                       U\text{ an open bisection}}}
    C_c(U),
\]
where functions in $C_c(U)$ are extended by zero outside $U$.
Then
\[
    \mathcal N_0\subseteq N_A(D),\qquad
    \mathcal N_0^*=\mathcal N_0,\qquad
    \overline{\operatorname{span}}(\mathcal N_0)=A.
\]
For $n\in C_c(U)$, $a\in C_c(\G)$, and $x\in \G^{(0)}$, the convolution formula gives
\[
    E(nan^*)(x)
    =
    \begin{cases}
        |n(\gamma)|^2a(s(\gamma)),
        & \text{if }\gamma\in U
          \text{ satisfies }r(\gamma)=x,\\
        0,
        & \text{if }x\notin r(U).
    \end{cases}
\]
which implies that $E(nan^*)=nE(a)n^*$ for $a\in C_c(\G)$. Then by continuity we have
\begin{equation}
\label{eq:groupoid-wcpou-equivariance}
    E(nan^*)=nE(a)n^*
    \qquad
    (n\in\mathcal N_0,\ a\in A).
\end{equation}

For every $\tau\in T(A)$, since the probability measure corresponding
to $\tau|_D$ is $\G$-invariant, we have $\tau|_D\circ E\in T(A)$ for $\tau\in T(A)$. Then by the Schwarz inequality for $E$, we have
\[
\begin{aligned}
    \|E(a)\|_{2,T(A)}^2
    &=
    \sup_{\tau\in T(A)}
    \tau\bigl(E(a)^*E(a)\bigr)\\
    &\leq
    \sup_{\tau\in T(A)}
    (\tau|_D\circ E)(a^*a)\\
    &\leq
    \|a\|_{2,T(A)}^2.
\end{aligned}
\]
Therefore, $\|E(a)\|_{2,T(A)}\leq\|a\|_{2,T(A)}$ for $a\in A$.

To verify that $D\subseteq A$ has weak CPoU, let $S\subseteq A^\omega$ be separable with respect to $\|\cdot\|_{2,T_\omega(A)}$, let $a_1,\ldots,a_k\in D_+$, and let $\delta>0$ satisfy
\[
    \sup_{\tau\in T(A)}
    \min_{1\leq i\leq k}\tau(a_i)
    <\delta.
\]
Let $q\in D_A^\omega\cap A'$ be a positive contraction such that $\tau(q)>0$ for any $\tau\in T_\omega(A).$ Choose a lift $(q_m)_{m=1}^\infty
    \in\ell^\infty(\mathbb N,D)_+^1$ of $q$.
For every $\tau\in T_\omega(A)$, centrality of $q$ and $\tau(q)>0$ imply that
\[
    A\ni a\longmapsto
    \frac{\tau(aq)}{\tau(q)}
\]
is a tracial state.
Hence $\min_{1\leq i\leq k}\tau(a_iq)
    <\delta\tau(q)$ for $\tau\in T_\omega(A)$.

Define
\[
    \Omega
    =
    \left\{
        m\in\mathbb N:
        \begin{array}{l}
            \rho(q_m)>0
            \text{ for every }\rho\in T(A),\\[2pt]
            \min_i\rho(a_iq_m)<\delta\rho(q_m)
            \text{ for every }\rho\in T(A)
        \end{array}
    \right\}.
\]
Then $\Omega\in\omega$.
Indeed, failure of the first condition on an $\omega$-large set would yield a sequence of traces whose associated limit
trace vanishes on $q$, which is a contradiction. Failure of the second condition on an $\omega$-large set
would similarly yield a limit trace $\rho$ satisfying $\min_i\rho(a_iq)\geq\delta\rho(q)$, which is again a contradiction.

Choose a countable $\|\cdot\|_{2,T_\omega(A)}$-dense subset $\{s_\ell:\ell\in\mathbb N\}\subseteq S$,
and choose bounded representative sequences $s_\ell=[(s_{\ell,m})_{m=1}^\infty]$. Since $\overline{\operatorname{span}}(\mathcal N_0)=A$ and $\mathcal N_0^*=\mathcal N_0$, for each $m$ there exists a finite self-adjoint set $\mathcal F_m\subseteq\mathcal N_0$ containing $1_A$, and a number $\eta_m>0$, such that every contraction $e\in A$ satisfying $\|[e,n]\|_{2,T(A)}<\eta_m$ for all $n\in\mathcal F_m$ also satisfies $\|[e,s_{\ell,m}]\|_{2,T(A)}<\frac1m$ for $\ell=1,\ldots,m$.

Put $M_m=\max_{n\in\mathcal F_m}\|n\|,\varepsilon_m =
\min\left\{
        \frac1m,
        \frac{\eta_m^2}{2M_m+1}
    \right\}$. For each $m\in\Omega$, we apply \cite[Proposition~4.3]{kopsacheilis2026uniform} with $q_m$, the positive elements $a_1,\ldots,a_k$, the finite set $\mathcal F_m$, tolerance $\varepsilon_m$,
and the constant approximate unit $h_j=1_A$.
This gives positive contractions
\[
    f_{1,m},\ldots,f_{k,m}\in A
\]
such that $\left\|\sum_{i=1}^k f_{i,m}-1_A\right\|_{2,T(A)}<\varepsilon_m$, $\|[f_{i,m},n]\|_{2,T(A)}<\varepsilon_m$ for $n\in\mathcal F_m,\ i=1,\ldots,k$,
and $\rho(a_i f_{i,m}q_m)<\delta\rho(f_{i,m}q_m)+\varepsilon_m$ for $\rho\in T(A),\ i=1,\ldots,k$.

For $m\in\Omega$, define $e_{i,m}=E(f_{i,m})\in D_+^1$.
For $m\notin\Omega$, put $e_{i,m}=k^{-1}1_A$. Set $e_i=[(e_{i,m})]\in D_A^\omega$. Then for $m\in\Omega$, we have
\[
\begin{aligned}
    \left\|
        \sum_{i=1}^k e_{i,m}-1_A
    \right\|_{2,T(A)}
    &=
    \left\|
        E\left(
            \sum_{i=1}^k f_{i,m}-1_A
        \right)
    \right\|_{2,T(A)}\\
    &\leq
    \left\|
        \sum_{i=1}^k f_{i,m}-1_A
    \right\|_{2,T(A)}\\
    &<
    \varepsilon_m
    \leq\frac1m.
\end{aligned}
\]
Since $\Omega\in\omega$, this proves
\begin{equation}
\label{eq:groupoid-wcpou-e-sum}
    \sum_{i=1}^k e_i=1_{A^\omega}.
\end{equation}

We next establish centrality.
Fix $m\in\Omega$, $i\in\{1,\ldots,k\}$,
$n\in\mathcal F_m$, and $\tau\in T(A)$.
Abbreviate
\[
    f=f_{i,m},\qquad
    e=E(f),\qquad
    \rho=\tau\circ E.
\]
Then $\rho\in T(A)$.
Expanding the commutator gives
\[
    \tau([e,n]^*[e,n])=\tau(n^*e^2n-n^*ene)+\tau(en^*ne-en^*en).
\]
Consequently,
\begin{equation}
\label{eq:groupoid-wcpou-commutator-split}
    \tau([e,n]^*[e,n])\leq C_0+C_1,
\end{equation}
where $C_0=\left|\tau(n^*e^2n-n^*ene)
\right|$ and $ C_1=\left|\tau(en^*ne-en^*en)\right|$.

Since $E$ is $D$-bimodular and $e=E(f)$,
we have $E(ef)=e^2$. Applying \eqref{eq:groupoid-wcpou-equivariance}
to $n^*$ yields $n^*e^2n=n^*E(ef)n=E(n^*efn)$. Moreover, since $n^*en\in D$, it follows that $n^*ene=E(n^*enf)$.
Hence $C_0=\left|\rho(n^*e[f,n])\right|$.
The Cauchy--Schwarz inequality and $0\leq e\leq1$ therefore imply
\begin{equation}
\label{eq:groupoid-wcpou-C0}
\begin{aligned}
    C_0
    &\leq
    \rho(n^*e^2n)^{1/2}
    \rho([f,n]^*[f,n])^{1/2}\\
    &\leq
    \|n\|\,
    \|[f,n]\|_{2,T(A)}\\
    &<
    M_m\varepsilon_m.
\end{aligned}
\end{equation}

Using the tracial property of $\tau$, we can rewrite $C_1=\left| \tau(nen^*e-ne^2n^*)\right|$. With $n^*$ in place of $n$, we similarly have 
\begin{equation}
\label{eq:groupoid-wcpou-C1}
    C_1
    \leq
    \|n\|\,
    \|[f,n^*]\|_{2,T(A)}
    <
    M_m\varepsilon_m,
\end{equation}
where we used $n^*\in\mathcal F_m$.

Combining
\eqref{eq:groupoid-wcpou-commutator-split},
\eqref{eq:groupoid-wcpou-C0},
and \eqref{eq:groupoid-wcpou-C1}, we have
\[
\begin{aligned}
    \|[e_{i,m},n]\|_{2,T(A)}^2
    &\leq
    2M_m\varepsilon_m\\
    &\leq
    \frac{2M_m}{2M_m+1}\eta_m^2\\
    &<
    \eta_m^2.
\end{aligned}
\]
Thus $\|[e_{i,m},s_{\ell,m}]\|_{2,T(A)}<\frac1m$ for $\ell\leq m$.

For each fixed $\ell$, taking the ultralimit gives $[e_i,s_\ell]=0$.
By density of $\{s_\ell\}$ in $S$, together with $\|[e_i,z]\|_{2,T_\omega(A)}\leq 2\|e_i\|\,\|z\|_{2,T_\omega(A)}$,
we obtain
\begin{equation}
\label{eq:groupoid-wcpou-e-central}
    e_i\in D_A^\omega\cap S'.
\end{equation}

Finally, fix $m\in\Omega$, $i\in\{1,\ldots,k\}$, and $\tau\in T(A)$.
Since $\rho(a_i f_{i,m}q_m)<\delta\rho(f_{i,m}q_m)+\varepsilon_m$ for $\rho\in T(A)$, and $a_i,q_m\in D$, we have
\begin{equation}
\label{eq:groupoid-wcpou-e-trace-estimate}
\begin{aligned}
    \tau(a_i e_{i,m}q_m)
    &=
    (\tau\circ E)(a_i f_{i,m}q_m)\\
    &<
    \delta(\tau\circ E)(f_{i,m}q_m)
    +\varepsilon_m\\
    &=
    \delta\tau(e_{i,m}q_m)
    +\varepsilon_m.
\end{aligned}
\end{equation}
Let $\tau\in T_\omega(A)$ be represented by a sequence $(\tau_m)\subseteq T(A)$.
Apply \eqref{eq:groupoid-wcpou-e-trace-estimate}
to $\tau_m$ and take the ultralimit.
Since $\Omega\in\omega$ and $\varepsilon_m\leq1/m$,
we obtain
\begin{equation}
\label{eq:groupoid-wcpou-e-trace}
    \tau(a_i e_iq)
    \leq
    \delta\tau(e_iq).
\end{equation}
Equations
\eqref{eq:groupoid-wcpou-e-sum},
\eqref{eq:groupoid-wcpou-e-central},
and \eqref{eq:groupoid-wcpou-e-trace}
establish all the requirements of weak CPoU.
\end{proof}

\section{Main results and examples}
In this section, we establish Theorem~\ref{thm:our main result for equivalence of GSBP} and Theorem~\ref{thm:equivalence between regularity properties}, and present several applications of our main results to concrete examples of groupoids.
\subsection{Groupoid small boundary property and uniform property $\Gamma$.}
Combining Theorem~\ref{thm:G0 has the relative uniform property gamma}, Theorem~\ref{thm: weak CPOU of groupoid C*-algebra}, \cite[Proposition~4.4]{kopsacheilis2026uniform} and \cite[Proposition~4.5]{kopsacheilis2026uniform} we have the following result.
\begin{thm}\label{thm:our main result for equivalence of GSBP} 
Let $\G$ be a second countable, Hausdorff, minimal, principal, topologically amenable \'{e}tale groupoid with compact infinite unit space $\G^{(0)}$. Assume that $M(\G)\neq\varnothing$. Then the following are equivalent:
\begin{enumerate}
   \item $\G$ has the groupoid small boundary property;
   \item $(C(\G^{(0)})\subseteq C_r^\ast (\G))$ has relative uniform property $\Gamma$;
   \item $(C(\G^{(0)})\subseteq C_r^\ast (\G))$ has CPoU.
\end{enumerate}
\end{thm}
\begin{proof}
The implication $(1)\Rightarrow (2)$ follows from Theorem~\ref{thm:G0 has the relative uniform property gamma}. The implication $(2)\Rightarrow (3)$ follows by Theorem~\ref{thm: weak CPOU of groupoid C*-algebra} and \cite[Proposition~4.4]{kopsacheilis2026uniform}. The implication $(3)\Rightarrow (1)$ is an immediate consequence of \cite[Proposition~4.5]{kopsacheilis2026uniform}.
\end{proof}

\subsection{Almost elementariness and tracial $\mathcal{Z}$-stability.}
Again let $\G$ be a second countable, Hausdorff, minimal, principal, topologically amenable \'{e}tale groupoid with compact infinite unit space $\G^{(0)}$. We now use Theorem~\ref{thm:our main result for equivalence of GSBP} to show that almost elementariness of $\G$ is equivalent to tracial $\mathcal Z$-stability of $C(\G^{(0)})\subseteq C_r^*(\G)$. We first recall some related notions (see \cite{ma2026elementaryetalegroupoids} for more details).
\begin{defn}\label{def:open-groupoid-castle}
Let $\G$ be a locally compact Hausdorff \'etale groupoid.
An \emph{open tower}\footnote{Since the definitions of tower and multisection were shown to be equivalent in \cite[Proposition~3.12]{ma2026elementaryetalegroupoids}, we adopt the latter as our definition of tower (see \cite[Definition~3.10]{ma2026elementaryetalegroupoids}).} in $\G$ is a family
\[
    \mathcal T=\{T_{i,j}:i,j\in I\}
\]
of nonempty open bisections indexed by a nonempty finite set $I$ such that
\begin{enumerate}
    \item the sets $T_{i,i}$, for $i\in I$, are pairwise disjoint
    subsets of $\G^{(0)}$;
    \item $T_{i,j}T_{j,k}=T_{i,k}$ for
    all $i,j,k\in I$.
\end{enumerate}
Recall that by \cite[Remark~3.11]{ma2026elementaryetalegroupoids} we have $s(T_{i,j})=T_{j,j}$, $r(T_{i,j})=T_{i,i}$ and $T_{i,j}^{-1}=T_{j,i}$ for all $i,j\in I$. The sets $T_{i,i}$ are called the \emph{levels} of $\mathcal T$,
and $|I|$ is its \emph{height}.

An \emph{open castle} $\mathcal{C}=\{C_{i,j}^l~|~i,j\in F_l,l\in I\}$ is a finite collection of open towers whose levels are pairwise disjoint across distinct towers. Moreover, we identify a castle $\mathcal C$ with the family of all its
bisections and write
\[
    |\mathcal C|:=\bigcup_{C\in\mathcal C}C,
    \qquad
    \mathcal{C}^{(0)}=\{C\subseteq \G^{(0)}~|~C\in \mathcal{C}\},
    \qquad 
    L(\mathcal C):=\bigcup_{C\in\mathcal C^{(0)}}C.
\]
We say a castle is \emph{compact open} if each of its bisections is compact and open.
\end{defn}

Now let $\mathcal D$ be an open castle in $\G$, and let $K\subseteq \G$ be a compact set. Put $K_{\mathrm{sym}}:=K\cup K^{-1}$. The \emph{$K$-shrinking}
of $\mathcal D$ is the family
\[
    \mathcal D^{-K}
    :=
    \bigl\{
       B\in\mathcal D:
       K_{\mathrm{sym}}B\subseteq|\mathcal D|
       \text{ and }
       BK_{\mathrm{sym}}\subseteq|\mathcal D|
    \bigr\},
\]
and we say an open castle $\mathcal C$ is \emph{$K$-extendable to $\mathcal D$} if $\mathcal C\subseteq\mathcal D^{-K}$. Then we record the notion of almost elementariness in measure.

\begin{defn}\label{def:elementariness in measure}
Let $\G$ be an \'{e}tale groupoid with a compact unit space. We say $\G$ is almost elementary in measure if for any compact set $K$ in $\G$, any $\epsilon>0$, and any finite open cover $\mathcal{V}$ of $\G^{(0)}$, there is an open castle $\mathcal{C}$ satisfying
\begin{enumerate}
    \item $\mathcal{C}$ is $K$-extendable;
    \item $\mathcal{C}^{(0)}$ refines $\mathcal{V}$, i.e., any level $C\in \mathcal{C}^{(0)}$ is contained in an open set $V\in\mathcal{V}$;
    \item $L(\mathcal{C})$ is full in $\G$ in the sense that $r(s^{-1}(L(\mathcal{C})))=\G^{(0)}$;
    \item $\mu(\G^{(0)}\setminus L(\mathcal{C}))\leq \epsilon$ for any $\mu\in M(\G)$.
\end{enumerate}
\end{defn}
It was shown in \cite[Remark~5.9]{ma2026elementaryetalegroupoids} that if $\G$ is in addition minimal, ample, second countable with $M(\G)\neq \varnothing$, then Definition~\ref{def:elementariness in measure} is equivalent to the definition of almost elementariness in measure in \cite[Definition~6.2]{ma2021fiberwise}. The following result is an immediate consequence of \cite[Corollary~12.16]{elliott2026uniform}. Here, we provide an alternative proof.

\begin{thm}\label{thm:GSBP implies almost elementary in measure}
Let $\G$ be a second countable, Hausdorff,
minimal, principal, topologically amenable \'etale groupoid with compact infinite unit space. If $M(\G)\neq\varnothing$ and $\G$ has the groupoid small boundary property, then $\G$ is almost elementary in measure.
\end{thm}

\begin{proof}
Let $Y, X_0,\pi,\text{ev}$ be as constructed in Proposition~\ref{prop:construction of compact metrizable zero-dimensional G-space} and let $Y_0=\text{ev}(X_0)$. Then $Y_0$ is Borel and $\G$-invariant. Moreover, recall that in the proof of Lemma~\ref{lem:definition of oita omega unital *-homomorphism}, we showed that for every $\mu\in M(\G)$, the measure $\nu_\mu := \text{ev}_*(\mu|_{X_0})$ is a $\G\ltimes Y$-invariant probability measure on $Y$.
Fix a compact set $K\subseteq \G$, a finite open cover $\mathcal V$ of $\G^{(0)}$, and $0<\varepsilon<1$. Enlarging $K$ to $K\cup K^{-1}\cup \G^{(0)}$, we may assume that $K=K^{-1}$ and $\G^{(0)}\subseteq K$. Let $q:\G\ltimes Y\to \G$ be the projection given by $q(\gamma,y)=\gamma$. The set
\[
    \widetilde K := q^{-1}(K)
       = \{(\gamma,y)\in K\times Y:s(\gamma)=\pi(y)\}
\]
is compact because $Y$ is compact and $s,\pi$ are continuous.

Since $\G\ltimes Y$ is ample, minimal, second countable and almost finite in measure by the proof of Proposition~\ref{prop:with G minimal, Y have relative uniform property gamma}, it follows that by \cite[Proposition~6.3]{ma2021fiberwise} $\G\ltimes Y$ is almost elementary in measure, i.e., there are compact open castles $\widetilde{\mathcal C}\subseteq\widetilde{\mathcal D}$ in $\G\ltimes Y$ such that $\widetilde{\mathcal C}$ is $\widetilde K$-extendable
to $\widetilde{\mathcal D}$, every
$\widetilde{\mathcal D}$-level is contained in $\pi^{-1}(V)$ for some
$V\in\mathcal V$, and
\[ 
\sup_{\nu\in M(\G\ltimes Y)}\nu\bigl(Y\setminus L(\widetilde{\mathcal C})\bigr)<\varepsilon.
\]
For an open set $P\subseteq Y$, put $P^\# := \G^{(0)}\setminus\pi(Y\setminus P)= \{x\in \G^{(0)}:\pi^{-1}(x)\subseteq P\}$, then $P^\#$ is open because $\pi$ is closed. Moreover, since $\pi$
is surjective, for any disjoint open sets $P_1,P_2\subseteq Y$ we have $P_1^\#\cap P_2^\#=\varnothing$.

Let $W\subseteq \G$ be an open bisection. Let $\theta_W:s(W)\to r(W)$ be the induced partial homeomorphism
and $\widetilde\theta_W$ be its lift to $Y$. For every open set $P\subseteq\pi^{-1}(s(W))$, we have $\bigl(\widetilde\theta_W(P)\bigr)^\#= \theta_W(P^\#)$.
Indeed, for $x\in s(W)$, the unique arrow in $W$ with source $x$ maps the whole fibre $\pi^{-1}(x)$ bijectively onto
$\pi^{-1}(\theta_W(x))$.

Consider a tower of $\widetilde{\mathcal D}$ and denote it by $\widetilde{\mathcal{D}}^l=\{\widetilde{D}^l_{i,j}~|~i,j\in I\}$. We claim that for any $i\in I$, the level $\widetilde{D}^l_{i,i}$ admits a finite clopen partition such that, for each member $P$ of the partition and each $j\in I$, there is an open bisection
$W\subseteq \G$ such that
\begin{equation}\label{eq:castle-fixed-bisections}
    q\bigl(\widetilde{D}^l_{j,i}\cap s^{-1}(P)\bigr)
    \subseteq W.
\end{equation}
Indeed, for each $j\in I$, the map $\varphi_j:t'\longmapsto q\bigl((s|_{\widetilde{D}^l_{j,i}})^{-1}(t')\bigr)$ is continuous on $\widetilde{D}^l_{i,i}$. Now fix $t\in \widetilde{D}^l_{i,i}$ and choose an open bisection $W^l_{j,i}$ of $\G$ containing $\varphi_j(t)$. Since $I$ is finite, hence the subset $\cap_{j\in I}\varphi_j^{-1}(W^l_{j,i})$  is an open neighbourhood of $t$ on which all these choices work simultaneously. Then compactness and zero-dimensionality of $\widetilde{D}^l_{i,i}$ give the required finite clopen partition.

Fix $i_0\in I$ and apply the above partition to $\widetilde{D}^l_{i_0,i_0}$. We refer to the elements of the resulting partition as pieces of the tower $\widetilde{\mathcal{D}^l}$. Fix a piece $P$, let $W_j\subseteq \G$ be the associated open bisection such that $q\bigl(\widetilde{D}^l_{j,i_0}\cap s^{-1}(P)\bigr)\subseteq W_j$. Moreover, set $P_j=\widetilde\theta_{W_j}(P)$, then we have $P_j^\#=\widetilde\theta_{W_j}(P)^\#=\theta_{W_j}(P^\#).$ For $P^\#\neq\varnothing$, put $E_j:=W_j\cap s^{-1}(P^\#)$ and $D_{i,j}:=E_iE_j^{-1}$ for $i,j\in I$. These bisections form an open tower in $\G$ with levels $P_j^\#$.
Indeed, since each $E_j$ has the same source $P^\#$ and the levels $\{\widetilde{D}^l_{j,j}\}_{j\in I}$ are pairwise disjoint, it follows that each $E_j$ has disjoint ranges, which implies that $D_{i,j}^{-1}=D_{j,i}$, $D_{i,j}D_{j,k}=D_{i,k}$ for $i,j,k\in I$, and the levels $\{D_{j,j}\}_{j\in I}$ are pairwise disjoint.

Since $\widetilde{\mathcal{D}}$ is a castle, by applying this construction to every tower of $\widetilde{\mathcal{D}}$ and discarding empty pieces, we obtain an open castle $\mathcal D$ in $\G$. Since $\widetilde{\mathcal{C}}\subseteq \widetilde{\mathcal{D}}$, we keep precisely those bisections of \(\mathcal D\) that correspond to members of \(\widetilde{\mathcal C}\). Moreover, since the construction preserves the multiplication and inverse relations among these bisections, they form a subcastle \(\mathcal C\subseteq\mathcal D\). If $P_j\subseteq\pi^{-1}(V)$,
then $P_j^\#\subseteq V$. The same property holds for other towers of $\widetilde{\mathcal{D}}$. Hence the levels of $\mathcal D$, and in particular those of $\mathcal C$, refine $\mathcal V$.

Now we show that
\begin{equation}\label{eq:castle-downstairs-extendability}
    K|\mathcal C|\subseteq|\mathcal D|.
\end{equation}
Take $a\in|\mathcal C|$ and $\gamma\in K$ with $s(\gamma)=r(a)$.
By construction, there are a piece $P$, a point $x\in P^\#$, and indices $i,j$ such that $a=w_i(x)w_j(x)^{-1}$, where $w_\ell(x):=(s|_{W_\ell})^{-1}(x)$. Choose $t\in\pi^{-1}(x)$, then $t\in P$ by definition of $P^\#$. For each $\ell\in I$, set $y_\ell=w_\ell(x)\cdot t$. Since $a=w_i(x)w_j(x)^{-1}$, the element $(a,y_j)$ belongs to $|\widetilde{\mathcal C}|$ and has range $y_i$. Since
$(\gamma,y_i)\in\widetilde K$ and $\widetilde{\mathcal C}$ is $\widetilde K$-extendable to $\widetilde{\mathcal D}$, we have $(\gamma,y_i)(a,y_j)\in|\widetilde{\mathcal D}|$. Consequently, there exists $k\in I$ such that the product above is the tower arrow from $y_j$ to $y_k$. Applying $q$ and using
\eqref{eq:castle-fixed-bisections}, we obtain $\gamma a=w_k(x)w_j(x)^{-1}\in D_{k,j}\subseteq|\mathcal D|$. This proves \eqref{eq:castle-downstairs-extendability}. Since $K=K^{-1}$, taking inverses on both sides of \eqref{eq:castle-downstairs-extendability} also implies $|\mathcal C|K\subseteq|\mathcal D|$. Thus $\mathcal C$ is $K$-extendable to $\mathcal D$.

For each $x\in X_0$ and each refined level $P_i$, the singleton-fibre condition satisfied by $X_0$ implies
\[
    x\in P_i^\#
    \quad\Longleftrightarrow\quad
    \text{ev}(x)\in P_i.
\]
Moreover, since for every $\mu\in M(\G)$ we have $\mu(\G^{(0)}\setminus X_0)=0$, it follows that $\mu\bigl(\G^{(0)}\setminus L(\mathcal C)\bigr)=\nu_\mu\bigl(Y\setminus L(\widetilde{\mathcal C})\bigr)$, which implies that
\begin{equation}\label{eq:downstairs-castle-remainder}
    \sup_{\mu\in M(\G)}
    \mu\bigl(\G^{(0)}\setminus L(\mathcal C)\bigr)<\varepsilon
\end{equation}
because $\nu_\mu\in M(\G\ltimes Y)$. Since $\G$ is minimal and $M(\G)\neq \varnothing$, by \cite[Remark 5.9]{ma2026elementaryetalegroupoids} we have that $L(\mathcal{C})$ is full in $\G$. Therefore, $\G$ is almost elementary in measure.
\end{proof}

We next recall two regularity properties for \'{e}tale groupoids and apply Theorem~\ref{thm:GSBP implies almost elementary in measure} to establish a connection between them. We first introduce the notion of almost elementariness which strengthens Definition~\ref{def:elementariness in measure} and replace the "measure-theoretic" by "topologically-theoretic".

\begin{defn}
\label{def:groupoid-comparison-of-open-tuples}
Let $\G$ be a locally compact Hausdorff \'etale groupoid with compact unit space.
\begin{enumerate}
    \item Let $K$ be a compact subset of $\G^{(0)}$ and $U\subseteq \G^{(0)}$. We write $K\prec_\G U$ if there is an open s-section $S$ such that $K\subseteq r(S)$ and $s(S)\subseteq U$.
    \item Let $U,V\subseteq \G^{(0)}$. We write $U\precsim_\G V$ if $K\prec_\G V$ for every compact subset $K\subseteq U$.
    \item Let $\mathcal O(\G^{(0)})$ denote the family of open subsets of $\G^{(0)}$, and put
\[
    \mathcal K(\G):=\bigsqcup_{n\geq1}\mathcal O(\G^{(0)})^n.
\]
Let $\mathbf U=(U_1,\ldots,U_n)$ and
$\mathbf V=(V_1,\ldots,V_m)$ belong to $\mathcal K(\G)$. We write $\mathbf U\precsim_{\G}^{\text{fb}} \mathbf V$ if, for every choice of compact sets $K_i\subseteq U_i$, there exist finite families
of open bisections $B_{ij}\subseteq \G$ and indices $\ell_{ij}\in\{1,\ldots,m\}$ such that
\begin{enumerate}
    \item $K_i\subseteq\bigcup_j s(B_{ij})$ for each
    $i=1,\ldots,n$;
    \item $r(B_{ij})\subseteq V_{\ell_{ij}}$ for every $i,j$;
    \item for each $\ell\in\{1,\ldots,m\}$, the sets
    $r(B_{ij})$ with $\ell_{ij}=\ell$ are pairwise disjoint.
\end{enumerate}
\end{enumerate}
 
\end{defn}

\begin{defn}\label{def:almost elementariness topologically}
Let $\G$ be a minimal \'{e}tale groupoid with a compact unit space. We say $\G$ is almost elementary if for any compact set $K\subseteq \G$, any nonempty open subset $O$ in $\G^{(0)}$, and any finite open cover $\mathcal{V}$ of $\G^{(0)}$, there is an open castle $\mathcal{C}$ satisfying
\begin{enumerate}
    \item $\mathcal{C}$ is $K$-extendable;
    \item $\mathcal{C}^{(0)}$ refines $\mathcal{V}$;
    \item $\mathcal{C}$ is nonempty;
    \item $\G^{(0)}\setminus L(\mathcal{C})\prec_\G O$.
\end{enumerate}
\end{defn}

Now we recall another regularity property of \'{e}tale groupoids, namely, groupoid strict comparison, which is closely related to elementariness in measure (see \cite{ma2026elementaryetalegroupoids}).
\begin{defn}\label{def: groupoid strict comparison}
Let $\G$ be a minimal \'{e}tale groupoid with a compact unit space. We say $\G$ has groupoid strict comparison (or simply groupoid comparison) if for any nonempty open sets $U,V\subseteq \G^{(0)}$, we have $U\precsim_\G V$ whenever $\mu(U)<\mu(V)$ for all $\mu\in M(\G)$.
\end{defn}

Combining Theorem~\ref{thm:GSBP implies almost elementary in measure} with \cite[Theorem~8.13]{ma2026elementaryetalegroupoids}, we obtain the following result, which reveals a connection between the two regularity properties.
\begin{cor}\label{cor:gsbp-comparison-implies-almost-elementary}
Let $\G$ be a second countable, Hausdorff,
minimal, principal, topologically amenable \'etale groupoid with compact infinite unit space. If $M(\G)\neq\varnothing$ and $\G$ has the groupoid small boundary property and groupoid strict comparison, then $\G$
is almost elementary.
\end{cor}

Our next aim is to show that almost elementariness of minimal \'{e}tale groupoids with compact unit spaces implies tracial $\mathcal{Z}$-stability of $C(\G^{(0)})\subseteq C_r^*(\G)$, thereby establishing a connection between the regularity of groupoids and the tracial regularity of their associated reduced C*-algebras. Let us first introduce some notation. For a nonnegative continuous function $f$ on a space $X$, write
\[
    \operatorname{coz}(f):=\{x\in X:f(x)>0\}.
\]
For a unital inclusion $D\subseteq A$, write $\mathrm{RN}_A(D):=\{v\in A:v^*Dv\subseteq D\}$. Moreover, for $a,b\in D_+$, we write $a\precsim_{(D\subseteq A)}b$ if there is a sequence $(v_m)_{m=1}^{\infty}$ in $\mathrm{RN}_A(D)$ such that $\|v_m^*bv_m-a\|\to 0$. 

\begin{defn}
\label{def:tracial-Z-stability-of-inclusion}
Let $D\subseteq A$ be a unital inclusion of $C^*$-algebras, and let $D_n\subseteq M_n$ denote the diagonal subalgebra.
The inclusion $D\subseteq A$ is \emph{tracially $\mathcal Z$-stable} if $D\neq\mathbb C1_A$ and the following
condition holds.

For every $n\geq1$, every $\varepsilon>0$, every finite set
$F\subseteq A$, and every $b\in D_+\setminus\{0\}$, there exists a completely positive contractive order zero map $\phi:M_n\to A$ such that
\begin{enumerate}
    \item $\phi(N_{M_n}(D_n))\subseteq N_A(D)$;
    \item $1_A-\phi(1_n)\precsim_{(D\subseteq A)} b$;
    \item $\|[\phi(z),a]\|<\varepsilon$ for every $a\in F$
    and every $z\in M_n$ with $\|z\|\leq1$.
\end{enumerate}
\end{defn}
We record the following observation, which relates $\precsim_\G$ and $\precsim_{(D\subseteq A)}$ underlying the definitions of almost elementariness and tracial $\mathcal{Z}$-stability.

\begin{lem}\label{lem:groupoid-comparison-implies-relative-comparison}
Let $\G$ be a Hausdorff \'etale groupoid with compact unit space, and set $D=C(\G^{(0)})$ and $A=C_r^*(\G)$.
Let $a,b\in D_+$. If $\operatorname{coz}(a)\precsim_\G\operatorname{coz}(b)$,
then $a\precsim_{(D\subseteq A)}b$. More precisely, for every $\delta>0$, there is an element $v_\delta\in\mathrm{RN}_A(D)$
such that
\[
    v_\delta^*bv_\delta=(a-\delta)_+.
\]
\end{lem}

\begin{proof}
Fix $\delta>0$ and set $K_\delta:=\{x\in \G^{(0)}:a(x)\geq\delta\}$. If $K_\delta=\varnothing$, take $v_\delta=0$. Otherwise, since $\G^{(0)}$ is Hausdorff compact, $K_\delta$ is a compact subset of $\operatorname{coz}(a)$.
By the definition of $\precsim_\G$, there is an open set $T\subseteq \G$ such that
\begin{equation}\label{eq:relative-comparison-range-section}
    r|_T\text{ is injective},\qquad
    K_\delta\subseteq s(T),\qquad
    r(T)\subseteq\operatorname{coz}(b).
\end{equation}

We claim that there exists a nonnegative function $\eta\in C_c(T)$ such that
\[
    K_\delta\subseteq s\bigl(\{\gamma\in T:\eta(\gamma)>0\}\bigr).
\]
Indeed, for each $x\in K_\delta$, choose $\gamma_x\in T$ with $s(\gamma_x)=x$ and a nonnegative function in $C_c(T)$ that is
positive at $\gamma_x$. Since $s$ is open, the source images of the positivity sets of these nonnegative functions form an open cover of $K_\delta$. Since $K_\delta$ is compact, a finite subcover and the sum of its corresponding functions give the required $\eta$.

View $\eta$ as an element of $C_c(\G)$ by extension by zero. Since $r|_T$ is injective, hence $T^{-1}T\subseteq \G^{(0)}$, which implies that $\eta^*D\eta\subseteq D$. Moreover, since $r(T)\subseteq \operatorname{coz}(b)$, we have $w:=\eta^*b\eta \in D_+$, and for every $x\in K_\delta$, we have $w(x)=\sum_{\substack{\gamma\in \G\\s(\gamma)=x}}|\eta(\gamma)|^2 b(r(\gamma))>0$. Thus $w$ is bounded away from zero on $K_\delta$. 

Then we can define $d:\G^{(0)}\to[0,\infty)$ by
\[
    d(x)=
    \begin{cases}
        \displaystyle
        \left(\frac{(a(x)-\delta)_+}{w(x)}\right)^{1/2},
            & w(x)>0,\\[6pt]
        0,  & w(x)=0.
    \end{cases}
\]
Since the support of $(a-\delta)_+$ is contained in $K_\delta$ and $w$ is bounded away from zero on $K_\delta$, hence $dwd=(a-\delta)_+$ and $d\in C(\G^{(0)})$. Set $v_\delta:=\eta d$. Since $\eta^*D\eta\subseteq D$ and $d\in D$,
we have $v_\delta\in\mathrm{RN}_A(D)$. Moreover, we have
\[
    v_\delta^*bv_\delta=d\eta^*b\eta d=dwd=(a-\delta)_+.
\]
Taking $\delta=1/m$ and letting $m\to\infty$ gives $a\precsim_{(D\subseteq A)}b$.
\end{proof}

\begin{prop}\label{prop:almost-elementary-implies-relative-tracial-Z}
Let $\G$ be a second countable, Hausdorff,
minimal, principal, topologically amenable \'etale groupoid with compact infinite unit space. If $M(\G)\neq\varnothing$ and $\G$ is almost elementary, then the inclusion $C(\G^{(0)})\subseteq C_r^*(\G)$ is tracially $\mathcal Z$-stable.
\end{prop}

\begin{proof}
Put $D=C(\G^{(0)})$ and $A=C_r^*(\G)$, and let $D_n\subseteq M_n$ denote the diagonal subalgebra. Since $\G^{(0)}$ is infinite, $D\neq\mathbb C1_A$. Fix $n\in\mathbb N$, $\varepsilon>0$,
a finite set $F\subseteq A$, and $b\in D_+\setminus\{0\}$.

Apply the construction in the proof of \cite[Theorem~13.11]{ma2026elementaryetalegroupoids},
with $b$ as the prescribed nonzero positive element. It gives a completely positive contractive order zero map
$\psi:M_n\to A$ satisfying $\|[a,\psi(z)]\|<\varepsilon$ for $a\in F,\ z\in M_n$ with $\|z\|\leq1$.

Let $\mathcal{E},\mathcal{F},e,\phi,\psi_f,\psi_g,\psi_{\chi\text{Comm}(\mathcal{F}_+,\mathcal{E}_+)}$ be as defined in the proof of \cite[Theorem~13.11]{ma2026elementaryetalegroupoids}. To prove $\psi(N_{M_n}(D_n))\subseteq N_A(D)$, let $(e_{ij})_{i,j=1}^n$ be the standard matrix units of $M_n$, and by \cite[Lemma~1.8]{liao2022almost}, it suffices to show that $\psi(e_{ij})\in N_A(D)$ for every $i,j$.

To see this, by the formula for $\psi$ in the proof of \cite[Theorem~13.11]{ma2026elementaryetalegroupoids}, we have
\[
    \psi(e_{ij})=(\psi_f\circ\psi_{\chi\text{Comm}(\mathcal{F}_+,\mathcal{E}_+)}\circ \phi(e_{ij}))\psi_g(e).
\]
We claim that the bisections occurring in
$\psi_{\chi\text{Comm}(\mathcal{F}_+,\mathcal{E}_+)}\circ \phi(e_{ij})$ have pairwise disjoint sources and pairwise disjoint ranges. Indeed, fix $i,j$ and let $\mathcal{F}_+=\mathcal{C}, \mathcal{E}_+=\mathcal{D}$, by the concrete definition of $\phi$ (see the proof of \cite[Lemma~13.10]{ma2026elementaryetalegroupoids}), the bisection in $Q_{\mathcal{T},D,i,j}$ indexed by the level $L\in Q_{\mathcal{T},D,1}$ has source $f_{\mathcal{T},D,j}(L)$ and range $f_{\mathcal{T},D,i}(L)$. Since both maps are injective, distinct choices of $L$ provide disjoint sources and disjoint ranges. The same holds across distinct inner towers, whose levels are disjoint. Under the canonical embedding $\psi_{\chi\text{Comm}(\mathcal{C},\mathcal{D})}$ (see also the first paragraph of \cite[Lemma~12.7]{ma2026elementaryetalegroupoids} for the concrete definition of $\psi_{\chi\text{Comm}(\mathcal{C},\mathcal{D})}$), these bisections are transported from each representative outer level $D$ to each level $D'$ of its tower. For a fixed $D'$, all sources and ranges are transported by the same homeomorphism, which preserves disjointness. For distinct $D'$, the transported sources and ranges lie in disjoint outer levels.
Hence the bisections occurring in
$\psi_{\chi\text{Comm}(\mathcal{F}_+,\mathcal{E}_+)}\circ \phi(e_{ij})$ have pairwise disjoint sources and pairwise disjoint ranges, which implies that their union is an open bisection. Therefore, $\psi_f\circ\psi_{\chi\text{Comm}(\mathcal{F}_+,\mathcal{E}_+)}\circ \phi(e_{ij})$ normalizes $D$. Moreover, since $\psi_g(e)\in D$ by definition of $e$, it follows that $\psi(e_{ij})\in N_A(D)$ for all $i,j$. Therefore, we have $\psi(N_{M_n}(D_n))\subseteq N_A(D)$.

With $b$ as the prescribed positive element, note that the final
paragraph of the proof of \cite[Theorem~13.11]{ma2026elementaryetalegroupoids} establishes the geometric subequivalence
\[
    \operatorname{coz}(1_A-\psi(1_{M_n (\mathbb{C})}))=\supp^0(1_A-\psi(1_{M_n (\mathbb{C})}))\precsim_\G\supp^0(b)=\operatorname{coz}(b),
\]
where $\supp^0(h)\coloneqq\{x\in \G^{(0)}:h(x)\neq0\}$ for $h\in C(\G^{(0)})$. Then applying Lemma~\ref{lem:groupoid-comparison-implies-relative-comparison} we have $1_A-\psi(1_{M_n (\mathbb{C})})\precsim_{(D\subseteq A)}b$. Therefore, $(D\subseteq A)$ is tracially $\mathcal Z$-stable.
\end{proof}

To complete the proof of Theorem~\ref{thm:equivalence between regularity properties}, we show that tracial $\mathcal{Z}$-stability of the inclusion $C(\G^{(0)})\subseteq C_r^*(\G)$ implies both uniform property $\Gamma$ and groupoid strict comparison. We first recall the groupoid semigroup and its states (see \cite{ma2022purely}).

\begin{defn}\label{def:groupoid-semigroup-W}
For $\mathbf U,\mathbf V\in\mathcal K(\G)$, write $\mathbf U\sim\mathbf V$ if both
$\mathbf U\precsim_{\G}^{\text{fb}} \mathbf V$ and
$\mathbf V\precsim_{\G}^{\text{fb}} \mathbf U$. The \emph{groupoid semigroup}
of $\G$ is
\[
    W(\G):=\mathcal K(\G)/{\sim}.
\]
Its addition and order are given by
\[
    [\mathbf U]+[\mathbf V]:=[(\mathbf U,\mathbf V)],
    \qquad
    [\mathbf U]\leq[\mathbf V]
    \quad\Longleftrightarrow\quad
    \mathbf U\precsim_\G^{\text{fb}} \mathbf V,
\]
where $(\mathbf U,\mathbf V)$ denotes concatenation of tuples. Moreover, the zero element is $[(\varnothing)]$. For an open set
$U\subseteq \G^{(0)}$, write $[U]:=[(U)]$ and $n[U]=[(\underbrace{U,\ldots,U}_{n\text{ copies}})]$.
\end{defn}

We also record the following notion, which will be useful in the proof of Proposition~\ref{prop:relative-tracial-Z-implies-gamma-and-comparison}.
\begin{defn}\label{def:state-on-groupoid-semigroup}
A \emph{state} on $W(\G)$ is an additive, order-preserving map
\[
    \lambda:W(\G)\longrightarrow[0,\infty]
\]
such that $\lambda(0)=0$. Given $u\in W(\G)$, we say that $\lambda$ is \emph{normalized at $u$} if $\lambda(u)=1$.
\end{defn}
For open sets $W,U\subseteq \G^{(0)}$, write $W\Subset U$ if $\overline W$ is compact and $\overline W\subseteq U$.
For tuples of the same length, write
\[
    (W_1,\ldots,W_n)\Subset(U_1,\ldots,U_n)
    \quad\Longleftrightarrow\quad
    W_i\Subset U_i \text{ for every } i=1,\ldots,n.
\]
Let $\lambda$ be a state on $W(\G)$. Its \emph{lower semicontinuous regularization} is the state $\bar\lambda$
given by
\[
    \bar\lambda([\mathbf U])
    :=
    \sup\bigl\{
        \lambda([\mathbf W]):
        \mathbf W\Subset\mathbf U
    \bigr\},
\]
and we say $\lambda$ is \emph{lower semicontinuous} if $\lambda=\bar\lambda$.

Now we are ready to prove the following result. Since parts of the proof are analogous to those in the group case (see \cite[Corollary~5.6]{kopsacheilis2026uniform} and \cite[Theorem~3.4]{liao2022almost}), we omit some of the corresponding details. 
\begin{prop}\label{prop:relative-tracial-Z-implies-gamma-and-comparison}
Let $\G$ be a second countable, Hausdorff,
minimal, principal, topologically amenable \'etale groupoid with compact infinite unit space. Set $D=C(\G^{(0)})$ and $A=C_r^*(\G)$. If $M(\G)\neq\varnothing$ and the inclusion $D\subseteq A$ is tracially $\mathcal Z$-stable, then the inclusion $D\subseteq A$ has uniform property $\Gamma$ and $\G$ has groupoid strict comparison.
\end{prop}

\begin{proof}
Since $\G^{(0)}$ is Hausdorff infinite and $\G$ is minimal, every orbit is infinite and $\{x\}$ is Borel for any $x\in \G^{(0)}$, which implies that $\mu(\{x\})=0$ for any $x\in \G^{(0)}$ and $\mu\in M(\G)$. Fix $x\in \G^{(0)}$, since $\G^{(0)}$ is second countable, compact and Hausdorff, we can choose decreasing compact neighbourhoods $K_m$ with intersection $\{x\}$. By weak$^*$ compactness of $M(\G)$ and upper semicontinuity of $\mu\mapsto\mu(K_m)$ we have
\[
    \sup_{\mu\in M(\G)}\mu(K_m)\longrightarrow 0.
\]
To prove $D\subseteq A$ has uniform property $\Gamma$, choose nonzero positive contractions $b_m\in D$ supported in $K_m$. Since $A$ is separable and every tracial state on $A$
restricts to a measure in $M(\G)$, equations (5.33)--(5.36) in the proof of \cite[Corollary~5.6]{kopsacheilis2026uniform} applies with these $b_m$. Indeed, for each $k\geq2$, the resulting asymptotically central order zero maps $M_k\to A$ have diagonal matrix units in $D$ and defects converging to zero in the uniform tracial $2$-norm. They therefore induce a unital $^*$-homomorphism $M_k\to A^\omega\cap A'$ whose diagonal projections witness
relative uniform property $\Gamma$.

To prove groupoid strict comparison, let $U,V\subseteq \G^{(0)}$ be nonempty open sets such that $\mu(U)<\mu(V)$ for all $\mu\in M(\G)$. Let $K\subseteq U$ be a nonempty compact set. Since $\G^{(0)}$ is compact Hausdorff, there exists a precompact open set $W$ with $K\subseteq W\subseteq \overline{W}\subseteq U$. Now fix $x_0\in V$ and set $V'=V\setminus\{x_0\}$, then $\mu(V')=\mu(V)$ for every $\mu\in M(\G)$.

We first claim that $(n+1)[W]\leq n[V']$ in Ma's groupoid semigroup $W(\G)$ for some $n\geq1$. Indeed, since $\G$ is minimal and $V'$ is open, for any $x\in \G^{(0)}$ there exists an open bisection $W_x\subseteq \G$ such that $x\in s(W_x)$ and $r(W_x)\subseteq V'$. Moreover, since $\G^{(0)}$ is compact, we may choose finite open bisections $\{W_i\}_{i=1}^r$ such that $\G^{(0)}=\cup_{i=1}^r s(W_i)$ and $r(W_i)\subseteq V'$. Then for any state $\lambda$ with $\lambda([V'])=1$, we have $\lambda([\G^{(0)}])\leq r\lambda([V'])<\infty$, which implies that $\bar\lambda$ is nontrivial. Since $\G^{(0)}$ is compact, metrizable and $\G$ is minimal, by \cite[Proposition~4.8, Theorem~4.11, Remark~4.13]{ma2022purely} we have that $\bar{\lambda}$ can be extended to a Borel regular $\G$-invariant measure $\mu_{\bar{\lambda}}$. Let $c=\bar{\lambda}([\G^{(0)}])$ and $\mu_{\bar{\lambda}}^1=\mu_{\bar{\lambda}}/c$, then $\mu_{\bar{\lambda}}^1\in M(\G)$, which implies that
\[
\lambda([W])\leq \bar{\lambda}([U])=c\mu_{\bar{\lambda}}^1(U)<c\mu_{\bar{\lambda}}^1(V)=c\mu_{\bar{\lambda}}^1(V')=\bar{\lambda}([V'])\leq \lambda([V']).
\]
Therefore, by $(iii)\Rightarrow (i)$ in \cite[Proposition~4.1]{ma2022purely}, there exists $n\in \N$ such that $(n+1)[W]\leq n[V']$.

Now take a positive contraction $f\in D$ such that $f|_K=1$, $\operatorname{supp}(f)\subseteq W$. Moreover, since $\G^{(0)}$ is metrizable and $V'$ is open, there exists a positive contraction $g\in D$ such that $\operatorname{coz}(g)=V'$. Since $n[W]\leq n[V']$, there exist labelled bisections providing an open $r$-section $O$ in $\G\times\mathcal R_n$
whose source covers $\operatorname{supp}(f)\times\{1,\ldots,n\}$ and whose range lies in $V'\times\{1,\ldots,n\}$. Here
$\mathcal R_n$ is the pair groupoid on $\{1,\ldots,n\}$. Let $g_n:\G^{(0)}\times \{1,\ldots,n\}\rightarrow [0,1]$ be defined by $g_n(y,j)=g(y)$ and let $O_m=O\cap r^{-1}(\{(y,j)~|~g_n(y,j)>\frac{1}{m}\})$. Since $\supp(f)$ is compact and $\supp(f)\times \{1,\ldots,n\}\subseteq \bigcup_{m\geq 1}s(O_m)$, there exists $m_0\in \N$ such that $\supp(f)\times \{1,\ldots,n\}\subseteq s(O_{m_0})$ and $g_n$ is bounded away from zero on $r(O_{m_0})$, which implies that there exists $\delta>0$ such that 
\[
\operatorname{coz}(f)\times \{1,\ldots,n\}\precsim_{\G\times \mathcal{R}_n} \operatorname{coz}((g-\delta)_+)\times \{1,\ldots,n\}.
\]
Then by Lemma~\ref{lem:groupoid-comparison-implies-relative-comparison} we have that
in this amplification gives, for every
$\eta>0$, there exists an element $v\in\mathrm{RN}_{M_n(A)}(D_n\otimes D)$
such that
\[
    v^*\bigl(1_n\otimes(g-\delta)_+\bigr)v
       =1_n\otimes(f-\eta)_+.
\]

Since $\G$ is minimal and $\G^{(0)}$ is compact, $x_0$ is not isolated and the spectrum $\sigma(g)=g(\G^{(0)})$. Moreover, since $g\in C(\G^{(0)})$ is positive on $V'=V\setminus\{x_0\}$ and $g(x_0)=0$, zero is not isolated in the spectrum of $g$. Therefore, we can apply the same argument and obtain equations (3.5)--(3.14) in the proof of \cite[Theorem~3.4]{liao2022almost} because all the conditions required for this argument are satisfied, which implies that $f\precsim_{(D\subseteq A)}g$. Now choose $t\in\mathrm{RN}_A(D)$ with $\|t^*gt-f\|<1/2$, and let $w=g^{1/2}t$, then $r(\supp^0(w))\subseteq \supp^0(g)\subseteq V$. Since $\G$ is principal, by \cite[Proposition~2.6]{liao2022almost} we have that $\supp^0(w)$ is an $r$-section. Moreover, for $x\in K$, we have
\[
    \sum_{s(\gamma)=x}|w(\gamma)|^2
       =(w^*w)(x)\geq f(x)-\|t^*gt-f\|>\tfrac12,
\]
hence $K\subseteq s(\supp^0(w))$. As $K\subseteq U$ is arbitrary, we have $U\precsim_\G V$. Therefore, $\G$ has groupoid strict comparison.
\end{proof}

Combining Theorem~\ref{thm:our main result for equivalence of GSBP}, Corollary~\ref{cor:gsbp-comparison-implies-almost-elementary}, Proposition~\ref{prop:almost-elementary-implies-relative-tracial-Z} and Proposition~\ref{prop:relative-tracial-Z-implies-gamma-and-comparison} we obtain the following theorem, which recovers \cite[Corollary~5.6]{kopsacheilis2026uniform} as a special case by considering transformation groupoids.

\begin{thm}\label{thm:equivalence between regularity properties}
Let $\G$ be a second countable, Hausdorff,
minimal, principal, topologically amenable \'etale groupoid with compact infinite unit space. Set $D=C(\G^{(0)})$ and $A=C_r^*(\G)$. If $M(\G)\neq\varnothing$, then the following are equivalent:
\begin{enumerate}
    \item $\G$ is almost elementary;
    \item the inclusion $C(\G^{(0)})\subseteq C_r^*(\G)$ is tracially $\mathcal{Z}$-stable;
    \item the inclusion $C(\G^{(0)})\subseteq C_r^*(\G)$ has uniform property $\Gamma$ and $\G$ has groupoid strict comparison;
    \item $\G$ has the groupoid small boundary property and groupoid strict comparison.
\end{enumerate}
\end{thm}

\subsection{Examples}
\subsubsection{Transformation groupoid}
Let $X$ be a locally compact Hausdorff space and $G$ be a countable discrete group with an action $G\curvearrowright X$ by homeomorphism. The \emph{transformation groupoid} $X\rtimes G$ is $X\times G$ as a topological space, whose unit space is $X\cong X\times\{1_G\}$. The groupoid structure is given by $s((x,g))=g^{-1}x, r((x,g))=x$ and $(x,g)(g^{-1}x,g')=(x,gg')$. Then $X\rtimes G$ is a locally compact Hausdorff \'{e}tale groupoid. Moreover, it is not hard to check that $X\rtimes G$ is topologically amenable if and only if the action $G\curvearrowright X$ is amenable (see, e.g., \cite{anantharaman2000amenable}).

Now applying Theorem~\ref{thm: weak CPOU of groupoid C*-algebra} and Theorem~\ref{thm:equivalence between regularity properties} to transformation groupoids, we recover \cite[Theorem~5.1]{kopsacheilis2026uniform} and \cite[Corollary~5.6]{kopsacheilis2026uniform}, and remove the amenability assumption in \cite[Theorem~5.1]{kopsacheilis2026uniform}.
\begin{cor}\label{cor:transformation groupoid weak CPOU}
Let $X$ be a compact metric space and let $\alpha:G\curvearrowright X$ be an action of a countable discrete group $G$ on $X$. If the set of $G$-invariant Borel probability measures $M_G (X)\neq \varnothing$, then the inclusion $(C(X)\subseteq C(X)\rtimes_r G)$ has weak CPoU.
\end{cor}

\begin{cor}\label{cor:transformation four regularity properties}
Let $X$ be a compact metric space, and let $\alpha:G\curvearrowright X$ be a free minimal action of a countably infinite discrete amenable group $G$. The following are equivalent:
\begin{enumerate}
    \item The action $\alpha$ is almost finite;
    \item the inclusion $(C(X)\subseteq C(X)\rtimes_r G)$ is tracially $\mathcal{Z}$-stable;
    \item the inclusion $(C(X)\subseteq C(X)\rtimes_r G)$ has uniform property $\Gamma$ and $\alpha$ has dynamical comparison;
    \item $\alpha$ has the small boundary property and dynamical comparison.
\end{enumerate}
\end{cor}
\begin{proof}
Since $G$ is amenable, the equivalence between almost finiteness of $\alpha$ and almost elementariness of $X\rtimes G$ follows from \cite[Theorem~9.12]{ma2026elementaryetalegroupoids} and \cite[Theorem~11.5]{ma2026elementaryetalegroupoids}. Moreover, the equivalence between small boundary property of $\alpha$ and groupoid small boundary property of $X\rtimes G$ follows from \cite[Example~6.8]{ma2026elementaryetalegroupoids}. Finally, since $\alpha$ is minimal, the equivalence between dynamical comparison and groupoid strict comparison follows from \cite[Example~8.4(1)]{ma2026elementaryetalegroupoids}. Then by Theorem~\ref{thm:equivalence between regularity properties} we finish the proof.
\end{proof}

\subsubsection{Orbit-breaking groupoid}
Let $\phi:X\to X$ be a minimal homeomorphism of an infinite compact metric space. We identify its transformation groupoid with its orbit equivalence relation via
\[
\mathcal{R}_\phi\coloneqq \{(x,\phi^n (x))~|~x\in X, n\in \mathbb{Z}\},
\]
\[
X\rtimes_\phi \mathbb{Z}\to \mathcal{R}_\phi,\qquad (x,n)\mapsto (x,\phi^{-n} (x)),
\]
 Transport the product topology on $X\rtimes_\phi \mathbb{Z}$ to $\mathcal{R}_\phi$ through this bijection. Let $Y\subseteq X$ be a closed nonempty subset of $X$ with $\phi^n(Y)\cap Y=\varnothing$ for any $n\in \mathbb{Z}\setminus \{0\}$; for instance, $Y$ can be a singleton. We define a subequivalence relation by
\[
\mathcal{R}_Y=\mathcal{R}_\phi\setminus\{(\phi^k(y),\phi^l(y))~|~y\in Y,~ l<1\leq k~\text{or}~k<1\leq l\}.
\]
The orbit-breaking groupoid is defined as $\mathcal{R}_Y$ whose topology is inherited from $\mathcal{R}_\phi$. The groupoid structure is given by $s(x_1,x_2)=x_2, r(x_1,x_2)=x_1, (x_1,x_2)^{-1}=(x_2,x_1)$ and $(x_3,x_2)(x_2,x_1)=(x_3,x_1)$. Then by \cite[Section~2]{deeley2024classifiable} we have that $\mathcal{R}_Y$ is \'{e}tale, minimal and topologically amenable. Moreover, since $X$ is compact metric and $\phi^n(x)\neq x$ for any $n\in \mathbb{Z}\setminus \{0\}$ and $x\in X$, we have that $\mathcal{R}_Y\subseteq \mathcal{R}_\phi$ is a second countable, Hausdorff and principal groupoid with a compact Hausdorff unit space $X$. Finally, since $X$ is compact and metrizable, there exists a $\phi$-invariant Borel probability measure on $X$, which implies that $M(\mathcal{R}_Y)\neq \varnothing$. Applying Theorem~\ref{thm:equivalence between regularity properties} to the orbit-breaking groupoid, we have the following result.
\begin{cor}\label{cor:orbit breaking groupoid, regularity property equivalence}
Let $X$ be an infinite compact metric space with a minimal homeomorphism $\phi:X\to X$. Let $Y\subseteq X$ be a closed non-empty subset of $X$ such that $\phi^n(Y)\cap Y=\varnothing$ for any $n\in\mathbb{N}\setminus\{0\}$, and $\mathcal{R}_Y$ be the associated orbit-breaking groupoid. Then the following are equivalent:
\begin{enumerate}
    \item $\mathcal{R}_Y$ is almost elementary;
    \item the inclusion $C(X)\subseteq C_r^*(\mathcal{R}_Y)$ is tracially $\mathcal{Z}$-stable;
    \item the inclusion $C(X)\subseteq C_r^*(\mathcal{R}_Y)$ has uniform property $\Gamma$ and $\mathcal{R}_Y$ has groupoid strict comparison;
    \item $\mathcal{R}_Y$ has the groupoid small boundary property and groupoid strict comparison.
\end{enumerate}
\end{cor}
\begin{rem}
The example constructed in \cite[Corollary~3.12]{ma2024almostmodels} satisfies \ref{cor:orbit breaking groupoid, regularity property equivalence}(1), hence it also satisfies the other three equivalent conditions therein.
\end{rem}
\bibliographystyle{plain}
\bibliography{reference}

\end{document}